\documentclass[a4paper, 11pt, oneside, onecolumn,sort&compress]{elsarticle}
\usepackage{amssymb}
\usepackage{mathrsfs}
\usepackage{amsfonts}
\usepackage{amsmath, amsthm, txfonts}
\usepackage[title]{appendix}
\usepackage[T1]{fontenc}
\usepackage{syntonly}
\usepackage{color}
\usepackage{mathtools}
\usepackage{enumerate}
\allowdisplaybreaks[2]
\newtheorem{theorem}{Theorem}[section]
\newtheorem{lemma}{Lemma}[section]
\newdefinition{remark}{Remark}[section]
\newdefinition{example}{Example}[section]
\newdefinition{proposition}{Proposition}[section]
\newdefinition{definition}{Definition}[section]
\newdefinition{corollary}{Corollary}[section]

\numberwithin{equation}{section}
\makeatletter
\def\ps@pprintTitle{%
	\let\@oddhead\@empty
	\let\@evenhead\@empty
	\let\@oddfoot\@empty
	\let\@evenfoot\@oddfoot}
\makeatother

\begin{document}
	\begin{frontmatter}
		\title{\textbf{Finite-time blow-up in a quasilinear attraction-repulsion chemotaxis system with spatially heterogeneous diffusion and superlinear logistic source}}
		
		\author{Xia Zhai}
		\ead{zhaixia924@163.com}
		
		\author{Tingfu Feng\corref{cor2}}
		\ead{fengtingfu@kmu.edu.cn}
		\cortext[cor2]{Corresponding author.}
		
		\author{Bo Wang}
		\ead{bowang0611@163.com}
		
		\address{Department of Mathematics, Kunming University, Kunming, Yunnan, 650214, China}
		
\begin{abstract}
	This paper investigates a quasilinear attraction-repulsion chemotaxis system with spatially heterogeneous diffusion and a superlinear logistic source
\begin{equation*}
	\left\{
	\begin{array}{l@{\qquad}l}
		u_t = \nabla\cdot\left(|x|^\beta(u+1)^{m_1-1}\nabla u - \chi u(u+1)^{m_2-1}\nabla v + \xi u(u+1)^{m_3-1}\nabla w\right) + \lambda u - \mu u^k, \\[2mm]
		0 = \Delta v - \dfrac{1}{|\Omega|}\displaystyle\int_{\Omega} u^{\alpha_1} \,dx + u^{\alpha_1}, \\[4mm]
        0 = \Delta w - \dfrac{1}{|\Omega|}\displaystyle\int_{\Omega} u^{\alpha_2} \,dx + u^{\alpha_2},
	\end{array}
	\right.
\end{equation*}
in the ball $\Omega=B_R(0)\subset\mathbb{R}^n$ $(n\ge 1)$, where $m_1,m_2,m_3\in\mathbb{R}$, $\beta,\chi,\xi,\alpha_1,\alpha_2,\lambda,\mu>0$, and $k>1$, subject to homogeneous Neumann boundary conditions. We establish local well-posedness and an extensibility criterion for classical solutions on $\overline{\Omega}\setminus\{0\}$. Furthermore, if $m_2=m_3>0$, $\alpha_1>\alpha_2>0$, $\beta>\max\{0,2-n\}$, and
\begin{equation*}
    m_2+\alpha_1 > \max\left\{k, \max\{m_1,1\}+\frac{2-\beta}{n}, 1+\alpha_2\right\},
\end{equation*}
then there exist constants $C,T,\tilde{\nu},q>0$ and $\gamma>\max\left\{1,\kappa-1,\frac{\kappa-1}{\max\{m_1,1\}},\frac{1}{m_2},\frac{1}{\alpha_2},\frac{1}{k}\right\}$, where $\kappa:=2-\frac{2}{n}+\frac{\beta}{n}>1$, such that for any suitably regular radially nonincreasing initial data $u_0$ satisfying
\begin{equation*}
	\frac{1}{|B_r(0)|}\int_{B_r(0)} u_0(x) \,dx \ge \frac{CT^{\tilde{\nu}} n}{(\gamma-1)r^n}\left(1-\left(\frac{T^q}{T^q+r^n}\right)^{\gamma-1}\right),
\end{equation*}
the solution blows up in finite time provided that $\mu>0$ is sufficiently small.
\end{abstract}


	\end{frontmatter}
	
	\section{Introduction}

  In realistic biological contexts, incorporating cell dynamics over appropriate time scales naturally motivates the investigation of the general attraction--repulsion chemotaxis system based on the Alzheimer's disease model of Luca et al. \cite{Luca2003},
\begin{equation}\label{1.2}
\left\{
\begin{array}{l@{\qquad}l}
u_t = \nabla\cdot\left(D(u)\nabla u - S(u)\nabla v + T(u)\nabla w\right) + h(u), & \text{in }\Omega\times(0,T_{\max}),\\[2mm]
\tau v_t = \Delta v - \phi(t,v) + f(u), & \text{in }\Omega\times(0,T_{\max}),\\[2mm]
\tau w_t = \Delta w - \psi(t,w) + g(u), & \text{in }\Omega\times(0,T_{\max}),\\[2mm]
u_\nu = v_\nu = w_\nu = 0, & \text{on }\partial\Omega\times(0,T_{\max}),\\[2mm]
u(x,0) = u_0(x),\quad v(x,0) = v_0(x),\quad w(x,0) = w_0(x), & x\in\overline{\Omega},
\end{array}
\right.
\end{equation}
where $\Omega\subset\mathbb{R}^n$ $(n\ge 1)$ is a bounded smooth domain, $\tau\in\{0,1\}$, and the model ingredients $D, S, T, h, \phi, \psi, f, g$ are sufficiently smooth functions.
 A substantial body of literature has been devoted to the canonical case where $D(u)\equiv 1$, $S(u)=\chi u$, $T(u)=\xi u$, $h(u)\equiv 0$, $\phi(t,v)=lv$, $\psi(t,w)=\delta w$, $f(u)=\alpha u$, and $g(u)=\zeta u$ with positive parameters $\chi,\xi,\alpha,l,\zeta,\delta$. In this setting, the threshold parameter $\Xi:=\chi\alpha-\xi\zeta$, which quantifies the competition between attraction and repulsion, governs the qualitative behavior of solutions. Specifically, for the parabolic-elliptic-elliptic system $(\tau=0)$, repulsion prevails when $\Xi<0$, ensuring that all solutions remain globally bounded in any dimension $n$; conversely, in the attraction-dominated regime $(\Xi>0)$ with $n=2$, finite-time blow-up may occur (see \cite{Guo2018,LiY2016,Tao2013,Viglialoro2019,Yu2017} and the references therein). For the fully parabolic system $(\tau=1)$, Tao and Wang \cite{Tao2013} proved that in two-dimensional domains, classical solutions are globally bounded for any reasonably regular initial data if $\Xi<0$ and either $l\equiv\delta$ or
	\begin{equation*}
		\int_{\Omega}\left(\chi v_0(x)-\xi w_0(x)\right)^2 \,dx \le C(\Omega),
	\end{equation*}
	for some domain-dependent constant $C(\Omega)>0$. In the attraction-dominated case $(\Xi>0)$ with $\tau=1$ and $n=2$, Fujie and Suzuki \cite{Fujie2019} established global boundedness in bounded domains under the assumptions $l=\delta$ and $\|u_0\|_{L^1(\Omega)} < \frac{4\pi}{\chi\alpha-\xi\zeta}$, while further relaxing the initial mass constraint to $\|u_0\|_{L^1(\Omega)} < \frac{8\pi}{\chi\alpha-\xi\zeta}$ and removing the condition $l=\delta$ in the radially symmetric setting. For the corresponding two-dimensional Cauchy problem in $\mathbb{R}^2$ $(\tau=1)$ with $\alpha=\zeta=1$ and $\chi-\xi>0$, Nagai, Seki, and Yamada derived global existence and boundedness in the subcritical mass regime \cite{Nagai2021a,Nagai2021b}, whereas in the critical mass case $\|u_0\|_{L^1(\mathbb{R}^2)} = \frac{8\pi}{\chi-\xi}$, Nagai and Yamada established global existence \cite{Nagai2020a} and subsequent uniform-in-time boundedness \cite{Nagai2020b}.
On the other hand, in three-dimensional radially symmetric bounded domains $(n=3, \tau=1)$, finite-time blow-up solutions were constructed by Lankeit \cite{Lankeit2021} under the condition $\Xi>0$ for suitably chosen initial mass $\|u_0\|_{L^1(\Omega)}=M>0$. Furthermore, when $\tau=0$ and the degradation terms take the nonlocal form $\phi(t,v)=\frac{1}{|\Omega|}\int_{\Omega}f(u)\,dx$ and $\psi(t,w)=\frac{1}{|\Omega|}\int_{\Omega}g(u)\,dx$, Liu and Li \cite{Liu2021} showed, among other results, that source terms with the asymptotic profiles $f(u)=\alpha u^{\alpha_1}$ and $g(u)=\zeta u^{\alpha_2}$ satisfying $\alpha_1>\frac{2}{n}$ and $\alpha_1>\alpha_2$ may lead to unbounded solutions in the absence of logistic growth. In contrast, even when $h\equiv 0$, Columbu, Frassu, and Viglialoro \cite{Columbu2023} established global boundedness of solutions under one of the following conditions: $\alpha_1<\alpha_2$; $\alpha_1=\alpha_2$ with $\Xi<0$; or $\alpha_2=\alpha_1\in(0,\frac{2}{n})$ with $\Xi\ge 0$.

Turning to chemotaxis systems with a superlinear logistic source $h(u)=\lambda u-\mu u^k$ $(\lambda,\mu>0, k>1)$, a central question is whether chemotactic cross-diffusion can overcome logistic damping to trigger finite-time blow-up. Even for the classical single-signal Keller-Segel prototype (i.e., \eqref{1.2} with $\tau = 0$, $D(u) \equiv 1$, $S(u) = u$, $T(u) \equiv 0$, $\phi(t,v) = v$, and $f(u) = u$), quadratic or superquadratic damping ($k \ge 2$) generally prevents blow-up (except when $k=2$, $n \ge 3$, and $\mu > 0$ is sufficiently small), whereas finite-time blow-up in the nonlocal variant $\phi(t,v) = \frac{1}{|\Omega|}\int_{\Omega} u \,dx$ was initially detected only in high dimensions $n \ge 5$ for $1 < k < \frac{3}{2} + \frac{1}{2n-2}$. In a seminal work, Winkler \cite{Winkler2018a} extended the blow-up analysis to low-dimensional balls $\Omega = B_R(0) \subset \mathbb{R}^n$ ($n \ge 3$) and proved that finite-time blow-up occurs for a dense set of radial initial data in $L^1(\Omega)$ provided that $k$ is restricted to the weak subquadratic range
	\begin{equation}\label{1.Winkler_k}
		1 < k < \begin{cases}
		\frac{7}{6}, & \text{if } n \in \{3, 4\}, \\
		1 + \frac{1}{2(n-1)}, & \text{if } n \ge 5.
		\end{cases}
	\end{equation}
	For attraction-repulsion systems with logistic damping, the interplay between cross-diffusion and nonlinear diffusion has been extensively studied \cite{Chiyo2020,Chiyo2021,Columbu2024,Lin2016,LiD2017}. In the fully parabolic case $(\tau=1)$, Chiyo, Mizukami, and Yokota \cite{Chiyo2020} established global boundedness in $n$-dimensional bounded domains with signal-dependent sensitivities, while Li, Mu, Lin, and Wang \cite{LiD2017} constructed global weak solutions under porous-medium-type diffusion. For the parabolic-elliptic-elliptic system $(\tau=0)$, Lin, Mu, and Gao \cite{Lin2016} derived criteria for both global boundedness and blow-up with nonlinear diffusion. Notably, for the spatially homogeneous counterpart of \eqref{1.2} with $D(u)=(u+1)^{m_1-1}$, $S(u)=\chi u(u+1)^{m_2-1}$, $T(u)=\xi u(u+1)^{m_3-1}$, $f(u)= (u+1)^{\alpha_1}$, and $g(u)= (u+1)^{\alpha_2}$, Columbu, D\'iaz Fuentes, and Frassu \cite{Columbu2024} recently proved global uniform-in-time boundedness for both local and nonlocal models when $\tau=0$ under the subcritical condition $m_2+\alpha_1 < \max\left\{m_3+\alpha_2, k, m_1+\frac{2}{n}\right\}$ (with analogous criteria for $\tau=1$). Specializing to our structural setting ($m_2=m_3$ and $\alpha_1>\alpha_2>0$), their nonlocal boundedness criterion simplifies to $m_2+\alpha_1 < \max\left\{k, m_1+\frac{2}{n}\right\}$, providing a sharp counterpart to the supercritical blow-up condition $m_2+\alpha_1 > \max\left\{k, \max\{m_1,1\}+\frac{2-\beta}{n}, 1+\alpha_2\right\}$ derived in the present paper under the degenerate diffusion weight $|x|^\beta$. Regarding finite-time blow-up in the canonical diffusive case $(D(u)\equiv 1, \tau=0)$, Chiyo et al. \cite{Chiyo2021} adapted the approach of \cite{Winkler2018a} to establish blow-up when $\Xi>0$ and either $k>1$ is sufficiently close to $1$ $(n\ge 1)$ or $k=2$ $(n\ge 3)$. More recently, for nonlocal nonlinear signal productions, blow-up criteria were obtained by Wang, Zhao, and Zhu \cite{WangCJ2023} for nonlinear diffusion with linear sensitivities, and subsequently extended by Columbu, Frassu, and Viglialoro \cite{Columbu2023b} to general nonlinear sensitivities.
	
In this paper,  we consider a quasilinear attraction--repulsion chemotaxis system with spatially heterogeneous diffusion and a superlinear logistic source
\begin{equation}\label{1-1}
\left\{
\begin{array}{l@{\qquad}l}
u_t = \nabla\cdot\left(|x|^\beta(u+1)^{m_1-1}\nabla u - \chi u(u+1)^{m_2-1}\nabla v + \xi u(u+1)^{m_3-1}\nabla w\right) \\[2mm]
\phantom{u_t = } + \lambda u - \mu u^k, & \text{in }\Omega\times(0,T_{\max}),\\[2mm]
0 = \Delta v - \dfrac{1}{|\Omega|}\displaystyle\int_{\Omega} u^{\alpha_1}\,dx + u^{\alpha_1}, & \text{in }\Omega\times(0,T_{\max}),\\[2mm]
0 = \Delta w - \dfrac{1}{|\Omega|}\displaystyle\int_{\Omega} u^{\alpha_2}\,dx + u^{\alpha_2}, & \text{in }\Omega\times(0,T_{\max}),\\[2mm]
u_\nu = v_\nu = w_\nu = 0, & \text{on }\partial\Omega\times(0,T_{\max}),\\[2mm]
u(x,0) = u_0(x), & x\in\overline{\Omega},\\[2mm]
\displaystyle\int_{\Omega} v(x,t)\,dx = \int_{\Omega} w(x,t)\,dx = 0, & \text{for all }t\in(0,T_{\max}),
\end{array}
\right.
\end{equation}
where $\Omega=B_R(0)\subset\mathbb{R}^n$, $m_1,m_2,m_3\in\mathbb{R}$, $\chi,\xi,\beta,\lambda,\mu,\alpha_1,\alpha_2>0$, $k>1$, and $\nu$ denotes the outward unit normal vector on $\partial\Omega$. In system \eqref{1-1}, $u(x,t)$, $v(x,t)$, and $w(x,t)$ stand for the microglial density, the concentration of the chemoattractant, and the concentration of the chemorepellent, respectively. The spatial weight $|x|^\beta$ modulates the nonlinear diffusion, and the logistic source $\lambda u - \mu u^k$ accounts for cell proliferation and death. The cross-diffusive terms $-\chi u(u+1)^{m_2-1}\nabla v$ and $\xi u(u+1)^{m_3-1}\nabla w$ capture the chemotactic movement of microglia toward higher chemoattractant concentrations with sensitivity $\chi$ and away from higher chemorepellent concentrations with sensitivity $\xi$. Compared with the classical Keller--Segel model \cite{Keller1970,Keller1971}, this dual mechanism generates richer biological patterns, yet it typically breaks the Lyapunov functional structure and thus raises substantial mathematical challenges.

	On the other hand, for a smoothly varying space-dependent diffusion coefficient $D(x)>0$, the Fokker-Planck equation reads as \cite{Gardiner1985,Redner2001,Risken1996}
	\begin{equation*}
		u_t = \Delta(D(x)u) = \nabla\cdot\left(D(x)\nabla u + u\nabla D(x)\right),
	\end{equation*}
	where $\Delta$ denotes the Laplace operator. More recently, Fl\"{u}chter \cite{Fluchter2025} investigated a single-signal parabolic-elliptic Keller-Segel system featuring the spatially degenerate diffusion
	$$\nabla\cdot\left(|x|^\beta\nabla u\right) = |x|^\beta\Delta u + \nabla(|x|^\beta)\cdot\nabla u,$$
	which exhibits a singularity at $x=0$ whenever $\beta<1$. For radial initial data, mass-conserving local classical solutions were constructed on the punctured domain $\overline{\Omega}\setminus\{0\}$, and finite-time blow-up was established for $n\ge 2$ via singular-weighted moment functionals when initial mass concentrates near the origin. Motivated by the above developments, the present paper investigates the well-posedness and blow-up dynamics of the attraction-repulsion system \eqref{1-1}, which couples the spatial weight $|x|^\beta$ with general nonlinearities $D(u)= (u+1)^{m_1-1}$, $S(u)= u(u+1)^{m_2-1}$, and $T(u)= u(u+1)^{m_3-1}$ $(m_1,m_2,m_3\in\mathbb{R})$ under superlinear logistic degradation ($k>1$). Expanding the divergence
  \begin{align*}
		\nabla\cdot\left(|x|^\beta(u+1)^{m_1-1}\nabla u\right) &= |x|^\beta(u+1)^{m_1-1}\Delta u + (u+1)^{m_1-1}\nabla(|x|^\beta)\cdot\nabla u \\
		&\quad + (m_1-1)|x|^\beta(u+1)^{m_1-2}|\nabla u|^2
	\end{align*}
	shows that, alongside spatial diffusion degeneracy, the diffusion operator becomes singular at $x=0$ for $\beta<1$. Consequently, classical solutions cannot generally be expected on the full cylinder $\overline{\Omega}\times(0,T_{\max})$, prompting us to formulate our pointwise analysis on the punctured domain $\overline{\Omega}\setminus\{0\}$.
	
\medskip
\noindent\textbf{Challenges and Strategies.}
Compared with the single-signal linear-flux prototype in \cite{Winkler2018a} and the degenerate-diffusion model without repulsion or logistic damping in \cite{Fluchter2025}, system \eqref{1-1} is substantially more intricate, as it simultaneously incorporates competing nonlocal attraction-repulsion signals, nonlinear porous-medium-type diffusion, nonlinear sensitivities, superlinear logistic damping ($k>1$), and the origin singularity $|x|^\beta$. By introducing the radial mass accumulation function $U(s,t)=\int_0^{s^{1/n}}\rho^{n-1}u(\rho,t)\,d\rho$ with $s=|x|^n$, we regularize the spatial singularity and transform the multi-dimensional cross-diffusion system into a scalar nonlocal parabolic equation amenable to comparison principles. Furthermore, because the logistic damping $\lambda u-\mu u^k$ destroys the scaling invariance required by classical static subsolutions, we design an explicit dynamic self-similar subsolution. By dynamically compressing its characteristic spatial scale as its amplitude grows, this ansatz ensures that chemotactic attraction dominates both degenerate diffusion and logistic damping near the origin, thereby enforcing localized gradient blow-up for $U$.
	
	We now state the main results of this paper. First, in system \eqref{1-1}, we denote the nonlocal spatial averages by
	\begin{equation}\label{1.3}
		\mathcal{M}_1(t):=\frac{1}{|\Omega|}\int_{\Omega} u^{\alpha_1}(x,t)\,dx,\qquad \mathcal{M}_2(t):=\frac{1}{|\Omega|}\int_{\Omega} u^{\alpha_2}(x,t)\,dx,
	\end{equation}
	and assume that the initial data $u_0$ satisfies
	\begin{equation}\label{1.4}
		\begin{cases}
			0\le u_0\in C^1(\overline{\Omega}),\\
			u_0 = u_0(|x|)\text{ is radially symmetric and nonincreasing},
		\end{cases}
	\end{equation}
	and
	\begin{equation}\label{1.5}
		\frac{\partial u_0}{\partial\nu}=0 \quad\text{on }\partial\Omega.
	\end{equation}
	
	\begin{definition}\label{Def1.1}
		Let $n\ge 1$, $R>0$, $\Omega=B_R(0)\subset\mathbb{R}^n$, $T>0$, and $\Omega_0:=\overline{\Omega}\setminus\{0\}$. Suppose that $u_0$ fulfills \eqref{1.4} and \eqref{1.5}. A triple of functions $(u,v,w)$ is called a classical solution of system \eqref{1-1} in $\Omega_0\times(0,T)$ if
		\begin{equation*}
			\begin{cases}
				u\in C^0(\Omega_0\times[0,T))\cap C^{2,1}(\Omega_0\times(0,T)),\\
				v,w\in C^{2,0}(\Omega_0\times(0,T)),
			\end{cases}
		\end{equation*}
		and $(u,v,w)$ satisfies system \eqref{1-1} pointwise in $\Omega_0\times(0,T)$.
	\end{definition}
	
	\begin{theorem}\label{Th1.1}
		Let $n\ge 1$, $R>0$, $\Omega=B_R(0)\subset\mathbb{R}^n$, $m_1\in\mathbb{R}$, $m_2=m_3\in\mathbb{R}$, $\chi,\xi,\lambda,\mu>0$, $k>1$, $\alpha_1>\alpha_2>0$, and $\beta>\max\{0,2-n\}$. Suppose that $u_0$ satisfies \eqref{1.4} and \eqref{1.5}. Then there exists a maximal existence time $T_{\max}\in(0,\infty]$ such that system \eqref{1-1} admits a unique radially symmetric classical solution $(u,v,w)$ in $\Omega_0\times(0,T_{\max})$ in the sense of Definition \ref{Def1.1}. Furthermore, $u\ge 0$ in $\Omega_0\times(0,T_{\max})$, and the solution satisfies the exact mass evolution identity
		\begin{equation*}
			\frac{d}{dt}\int_{\Omega} u(x,t)\,dx = \int_{\Omega}\left(\lambda u - \mu u^k\right) \,dx \quad\text{for all }t\in(0,T_{\max}).
		\end{equation*}
		Finally, the extensibility criterion holds:
		\begin{equation*}
			T_{\max}=\infty \quad\text{or}\quad \limsup_{t\nearrow T_{\max}}\|u(\cdot,t)\|_{L^\infty(\Omega)}=\infty.
		\end{equation*}
	\end{theorem}
	
	\begin{theorem}\label{Th1.2}
		Assume the hypotheses of Theorem \ref{Th1.1} hold, and suppose further that
		\begin{equation}\label{1.6}
			m_2 = m_3 > 0 \quad \text{and} \quad m_2 + \alpha_1 > \max\left\{k, \max\{m_1, 1\} + \frac{2-\beta}{n}, 1+\alpha_2\right\}.
		\end{equation}
		Then there exist constants $C > 0$, $T > 0$, $\tilde{\nu} > 0$, $q > 0$, and $\gamma>\max\left\{1,\kappa-1,\frac{\kappa-1}{\max\{m_1,1\}},\frac{1}{m_2},\frac{1}{\alpha_2},\frac{1}{k}\right\}$, where $\kappa:=2-\frac{2}{n}+\frac{\beta}{n}>1$, such that for any initial data $u_0$ satisfying
		\begin{equation}\label{1.7}
			\frac{1}{|B_r(0)|}\int_{B_r(0)} u_0(x) \,dx \ge \frac{CT^{\tilde{\nu}} n}{(\gamma-1)r^n}\left(1 - \left(\frac{T^q}{T^q+r^n}\right)^{\gamma-1}\right) \quad \text{for all } r \in (0, R],
		\end{equation}
		and any sufficiently small $\mu > 0$, the corresponding unique classical solution $(u, v, w)$ blows up in finite time; that is, $T_{\max} < \infty$ and
		\begin{equation*}
			\limsup_{t \nearrow T_{\max}} \|u(\cdot, t)\|_{L^\infty(\Omega)} = \infty.
		\end{equation*}
	\end{theorem}
\medskip
\noindent\textbf{Remark 1.1.}
 It is instructive to compare Theorem \ref{Th1.2} with existing blow-up results. First, rather than confining $k$ to the narrow subquadratic regime \eqref{1.Winkler_k} near $1$ as in \cite{Winkler2018a}, the interplay between nonlinear sensitivity ($m_2 = m_3 > 0$) and degenerate diffusion ($\beta > \max\{0, 2-n\}$) in \eqref{1.6} enables us to establish finite-time blow-up in any dimension $n \ge 1$ for any superlinear degradation $k > 1$. Second, we compare our findings with those of Columbu et al. \cite{Columbu2023b} for the spatially homogeneous version of system \eqref{1.2} with $\tau = 0$, $D(u) = (u+1)^{m_1-1}$, $S(u) = \chi u(u+1)^{m_2-1}$, $T(u) = \xi u(u+1)^{m_3-1}$, $h(u) = \lambda u - \mu u^k$, $\phi(t,v) = \frac{1}{|\Omega|}\int_{\Omega} u^{\alpha_1} \,dx$, $f(u) = u^{\alpha_1}$, $\psi(t,w) = \frac{1}{|\Omega|}\int_{\Omega} u^{\alpha_2} \,dx$, and $g(u) = u^{\alpha_2}$. Specifically, Columbu et al. \cite{Columbu2023b} proved that: (i) any \emph{given} solution blowing up in $L^\infty(\Omega)$ at a finite time $T_{\max}$ also blows up in $L^p(\Omega)$ for all $p > \frac{n}{2}(m_2 - m_1 + {\alpha_1})$; (ii) explicit lower bounds for $T_{\max}$ hold in suitable $L^p(\Omega)$-norms via Osgood's criterion; and (iii) in the radial setting with $m_2 = m_3 > 0$, finite-time blow-up solutions \emph{exist} for concentrated initial data if ${\alpha_1} > {\alpha_2}$ and $m_2 + {\alpha_1} > \max\{\max\{m_1,0\} + \frac{2}{n}k, k\}$, with $k>1$ and arbitrary $\mu > 0$. In contrast, our blow-up analysis of system \eqref{1-1} highlights three key features:
	\begin{itemize}
		\item
While $m_2$ and $m_3$ can be independent in (i) and (ii) above, proving the actual existence of blow-up solutions requires $m_2 = m_3 > 0$ in both \cite[Theorem 3]{Columbu2023b} and Theorem \ref{Th1.2}. As noted in \cite[Section 3.4 and Remark 3]{Columbu2023b}, when $m_2 \neq m_3$, the transformation $z = \chi v - \xi w$ fails to reduce the system to a single-signal equation. In our comparison-principle framework, setting $m_2 = m_3$ is even more crucial: it merges the cross-diffusion terms and yields an effective signal production $f(u) = \chi u^{\alpha_1} - \xi u^{\alpha_2}$, which is essential for establishing the monotonicity of the nonlocal integral kernel required in Lemma \ref{L2.4}.

		\item Stronger attraction than repulsion ($\alpha_1 > \alpha_2 > 0$) naturally preserves attraction dominance at high concentrations. Moreover, the degenerate weight $|x|^\beta$ ($\beta > \max\{0, 2-n\}$) shifts the homogeneous scaling $\frac{2}{n}$ to $\frac{2-\beta}{n}$, yielding condition \eqref{1.6}. Physically, the origin degeneracy ($\beta > 0$) impedes outward cell dispersion, lowering the critical sensitivity threshold $m_2$ required for blow-up.
		\item Employing a moment-functional method on a small ball $B_{r_0}(0)$ allows \cite{Columbu2023b} to handle arbitrary $\mu > 0$, but couples $k$ with $\frac{2}{n}$ in the threshold $\max\{m_1,0\} + \frac{2}{n}k$ and makes the initial mass bound depend on $\mu$. Conversely, to handle the singularity on $\Omega_0$ under superlinear degradation ($k > 1$), we construct an explicit dynamic self-similar subsolution. Here, the profile constants ($C, T, \tilde{\nu}, q, \gamma$) and initial mass average in \eqref{1.7} are fixed \emph{a priori}, while $\mu$ is chosen sufficiently small to ensure the monotonicity hypothesis of Lemma \ref{L2.4} and prevent the $-\mu u^k$ term from quenching the subsolution, thereby decoupling $k$ from the diffusive scaling $\frac{2-\beta}{n}$.
	\end{itemize}
	
	The remainder of this paper is organized as follows. In Section 2, we transform system \eqref{1-1} into a scalar nonlocal parabolic equation via the mass accumulation function and establish a corresponding comparison principle. Section 3 is devoted to constructing a dynamic self-similar subsolution and deriving finite-time gradient blow-up for the reduced problem. Finally, the proofs of Theorems \ref{Th1.1} and \ref{Th1.2} are completed in Section 4.
	
	\section{Preliminaries}
	
	In this section, we prepare the analytical tools required for the proofs of Theorems \ref{Th1.1} and \ref{Th1.2}. By exploiting radial symmetry and introducing the mass accumulation function, we first transform system \eqref{1-1} into a scalar nonlocal parabolic problem, and subsequently establish a tailored comparison principle. Furthermore, $u\ge 0$ in $\Omega\times(0,T_{\max})$, and $v,w$ are radially symmetric with respect to $|x|$. We set $m_2=m_3\in\mathbb{R}$, $z=\chi v-\xi w$, $m(t)=\chi \mathcal{M}_1(t)-\xi \mathcal{M}_2(t)$, $\mathcal{M}_i(t)$ as defined in \eqref{1.3}, and $f(u)=\chi u^{\alpha_1}-\xi u^{\alpha_2}$ in system \eqref{1-1}, where
	\begin{equation}\label{2.1}
		m(t)=\frac{\chi}{|\Omega|}\int_{\Omega} u^{\alpha_1} \,dx- \frac{\xi}{|\Omega|}\int_{\Omega} u^{\alpha_2}\,dx.
	\end{equation}
	Then system \eqref{1-1} can be rewritten as
	\begin{equation}\label{2.2}
		\left\{
		\begin{array}{l@{\qquad}l}
			u_t = \nabla\cdot\left(|x|^\beta(u+1)^{m_1-1}\nabla u - u(u+1)^{m_2-1}\nabla z\right) + \lambda u - \mu u^k, & \text{in }\Omega\times(0,T_{\max}),\\[2mm]
			0 = \Delta z - m(t) + f(u), & \text{in }\Omega\times(0,T_{\max}),\\[2mm]
			u_\nu = z_\nu = 0, & \text{on }\partial\Omega\times(0,T_{\max}),\\[2mm]
			u(x,0) = u_0(x), & x\in\overline{\Omega},\\[2mm]
			\displaystyle\int_{\Omega} z(x,t)\,dx = 0, & \text{for all }t\in(0,T_{\max}).
		\end{array}
		\right.
	\end{equation}
	In the radially symmetric setting, we adopt the approach developed in \cite{Winkler2018b} to reduce system \eqref{2.2}. By defining $r:=|x|$ and considering $\Omega=B_R(0)\subset\mathbb{R}^n$ with $n\ge 1$ and some $R>0$, the radially symmetric local solution $(u,z)=(u(r,t),z(r,t))$ satisfies the ensuing scalar boundary value problem
	\begin{equation}\label{2.3}
		\left\{
		\begin{array}{l@{\qquad}l}
			r^{n-1}u_t = \left(r^{n-1+\beta}(u+1)^{m_1-1}u_r\right)_r - \left(r^{n-1}u(u+1)^{m_2-1}z_r\right)_r  \\[2mm]
    \phantom{r^{n-1}u_t = }+ \lambda r^{n-1}u - \mu r^{n-1}u^k, & r\in(0,R),\ t\in(0,T_{\max}), \\[2mm]
			0 = \left(r^{n-1}z_r\right)_r - r^{n-1}m(t) + r^{n-1}f(u), & r\in(0,R),\ t\in(0,T_{\max}),\\[2mm]
			u_r = z_r = 0, & r=R,\ t\in(0,T_{\max}),\\[2mm]
			u(r,0) = u_0(r), & r\in(0,R],\\[2mm]
			\displaystyle\int_0^R r^{n-1}z(r,t)\,dr = 0, & \text{for all }t\in(0,T_{\max}).
		\end{array}
		\right.
	\end{equation}
	Following the analytical framework established by J\"{a}ger and Luckhaus \cite{Jager1992}, we define the mass accumulation function
	\begin{equation}\label{2.4}
		U(s,t):=\int_0^{s^{\frac{1}{n}}} \rho^{n-1}u(\rho,t)\,d\rho \quad\text{for }s\in[0,R^n]\text{ and }t\in[0,T_{\max}),
	\end{equation}
	which yields
	\begin{equation*}
		U_s(s,t)=\frac{1}{n}u(s^{\frac{1}{n}},t) \quad\text{and}\quad U_{ss}(s,t)=\frac{1}{n^2}s^{\frac{1}{n}-1}u_r(s^{\frac{1}{n}},t) \quad\text{for }s\in(0,R^n)\text{ and }t\in(0,T_{\max}).
	\end{equation*}
	With this transformation, system \eqref{2.3} can be reduced to the following scalar Dirichlet problem
	\begin{equation}\label{2.5}
		\left\{
		\begin{array}{l@{\qquad}l}
			U_t(s,t) = n^2 s^\kappa (nU_s+1)^{m_1-1}U_{ss} - sm(t)U_s(nU_s+1)^{m_2-1} & \\[2mm]
			\phantom{U_t(s,t) = } + U_s(nU_s+1)^{m_2-1}\displaystyle\int_0^s f(nU_s(\sigma,t))\,d\sigma  & \\
            \phantom{U_t(s,t) = } - \mu n^{k-1}\int_0^s U_s^k(\sigma,t)\,d\sigma + \lambda U, & s\in(0,R^n),\ t\in(0,T_{\max}),\\[3mm]
			U(0,t) = 0,\quad U(R^n,t) = \dfrac{M(t)}{\omega_n}, & t\in(0,T_{\max}),\\[2mm]
			U(s,0) = U_0(s), & s\in(0,R^n),
		\end{array}
		\right.
	\end{equation}
	where $\kappa:=2-\frac{2}{n}+\frac{\beta}{n}>1$, $\omega_n = n|B_1(0)|$, $M(t):=\int_{\Omega} u(x,t)\,dx$, and $U_0(s):=\int_0^{s^{\frac{1}{n}}}\rho^{n-1}u_0(\rho)\,d\rho$.
	
	The radially symmetric solutions to system \eqref{2.2} preserve both the rotational invariance and the spatial monotonicity of the initial data.
	
	\begin{lemma}\label{L2.1}
		Let $u_0$ satisfy \eqref{1.4} and \eqref{1.5}, and let $\alpha_1>\alpha_2>0$. Then the following relation holds
		\begin{equation*}
			U_{ss}(s,t)\le 0 \quad\text{for all }s\in(0,R^n)\text{ and }t\in(0,T_{\max}).
		\end{equation*}
	\end{lemma}
	\begin{proof}
		The proof relies on minor adjustments to Lemma 3.2 in Wang et al. \cite{WangCJ2023} or Lemma 2.2 in Winkler \cite{Winkler2018b}.
	\end{proof}
	
	Since \eqref{2.3} still contains a degenerate diffusion term, we consider a nondegenerate approximating problem. For $\varepsilon\in(0,R)$, we consider the following system
\begin{equation}\label{2.6}
		\left\{
		\begin{array}{l@{\qquad}l}
			u_{\varepsilon,t} = r^{1-n}\left(r^{n-1+\beta}(u_\varepsilon+1)^{m_1-1}u_{\varepsilon,r} - r^{n-1}u_\varepsilon(u_\varepsilon+1)^{m_2-1}z_{\varepsilon,r}\right)_r + \lambda u_\varepsilon - \mu u_\varepsilon^k, & r\in(\varepsilon,R),\ t>0,\\[2mm]
			0 = r^{1-n}\left(r^{n-1}z_{\varepsilon,r}\right)_r - m_\varepsilon(t) + f(u_\varepsilon), & r\in(\varepsilon,R),\ t>0,\\[2mm]
			u_{\varepsilon,r}(\varepsilon,t) = u_{\varepsilon,r}(R,t) = 0, & t>0,\\[2mm]
			z_{\varepsilon,r}(\varepsilon,t) = z_{\varepsilon,r}(R,t) = 0, & t>0,\\[2mm]
			\displaystyle\int_\varepsilon^R z_\varepsilon(r,t)r^{n-1}\,dr = 0, & t>0,\\[2mm]
			u_\varepsilon(r,0) = u_0(r), & r\in[\varepsilon,R],
		\end{array}
		\right.
	\end{equation}
	where $m_\varepsilon(t):=\frac{1}{|\Omega_\varepsilon|}\int_{\Omega_\varepsilon} f(u_\varepsilon(x,t))\,dx$ with $\Omega_\varepsilon := B_R(0)\setminus \overline{B_\varepsilon(0)}$.
	
	\begin{lemma}\label{L2.2}
		Let $n\ge 1$, $R>0$, $k>1$, $\alpha_1>\alpha_2>0$, and $\beta>\max\{0,2-n\}$. Suppose $u_0$ satisfies \eqref{1.4} and \eqref{1.5}. Let $(u,z)$ be a radially symmetric classical solution to \eqref{2.3} in the sense of Definition \ref{Def1.1} on $\Omega_0\times[0,T_{\max})$. Then the mass-evolution identity holds
		\begin{equation*}
			\frac{d}{dt}\int_0^R \rho^{n-1}u(\rho,t)\,d\rho = \int_0^R \left(\lambda\rho^{n-1}u(\rho,t) - \mu\rho^{n-1}u^k(\rho,t)\right)d\rho \quad\text{for all }t\in(0,T_{\max}).
		\end{equation*}
	\end{lemma}
	\begin{proof}
		Define $M_\varepsilon(t):=\int_{\Omega_\varepsilon} u_\varepsilon(x,t)\,dx$, $\Omega_\varepsilon := B_R(0)\setminus \overline{B_\varepsilon(0)}$. Multiplying both sides of the $u_\varepsilon$-equation in \eqref{2.6} by the volume measure $\omega_n r^{n-1}$, integrating over $(\varepsilon,R)$, and applying the homogeneous Neumann boundary conditions $u_{\varepsilon,r}=z_{\varepsilon,r}=0$, yields
		\begin{equation*}
			\frac{d}{dt}\int_\varepsilon^R u_\varepsilon(\rho,t)\omega_n\rho^{n-1}\,d\rho = \int_\varepsilon^R u_{\varepsilon,t}(\rho,t)\omega_n\rho^{n-1}\,d\rho = \int_\varepsilon^R \left(\lambda u_\varepsilon - \mu u_\varepsilon^k(\rho,t)\right)\omega_n\rho^{n-1}\,d\rho.
		\end{equation*}
		Applying H\"{o}lder's inequality for $k>1$, we have
		\begin{equation*}
			\int_\varepsilon^R u_\varepsilon\omega_n\rho^{n-1}\,d\rho \le \left(\int_\varepsilon^R \omega_n\rho^{n-1}\,d\rho\right)^{\frac{k-1}{k}}\left(\int_\varepsilon^R u_\varepsilon^k(\rho,t)\omega_n\rho^{n-1}\,d\rho\right)^{\frac{1}{k}}
		\end{equation*}
		and
		\begin{equation*}
			\int_\varepsilon^R u_\varepsilon^k\omega_n\rho^{n-1}\,d\rho \ge \left(\int_\varepsilon^R \omega_n\rho^{n-1}\,d\rho\right)^{1-k} M_\varepsilon^k(t).
		\end{equation*}
		From the above estimate, we obtain
		\begin{equation*}
			M_\varepsilon'(t) \le \lambda M_\varepsilon(t) - \mu\left(\int_\varepsilon^R \omega_n\rho^{n-1}\,d\rho\right)^{1-k} M_\varepsilon^k(t).
		\end{equation*}
		Solving this differential inequality yields a global uniform upper bound independent of $\varepsilon>0$ and $t\in(0,T_{\varepsilon,\max})$:
		\begin{equation*}
			M_\varepsilon(t) \le M_{\max}:=\max\left\{M_0, \left(\frac{\lambda}{\mu}|\Omega|^{k-1}\right)^{\frac{1}{k-1}}\right\},
		\end{equation*}
		where $M_0=\int_0^R u_0(\rho)\omega_n\rho^{n-1}\,d\rho$.
		Combined with Lemma \ref{L2.1}, namely $u_{\varepsilon,r}(r,t)\le 0$, and the uniform $L^1$-boundedness of mass, for any $\hat{v}\in(0,R)$ and $r\ge \hat{v}$, we have
		\begin{equation*}
			M_{\max} \ge \int_{\hat{v}/2}^{\hat{v}} u_\varepsilon(s,t)\omega_n s^{n-1}\,ds \ge u_\varepsilon(\hat{v},t)\omega_n\int_{\hat{v}/2}^{\hat{v}} s^{n-1}\,ds.
		\end{equation*}
		This indicates that for any $\hat{v}>0$ and $r\in[\hat{v},R]$, $u_\varepsilon(r,t)$ is bounded by a constant completely independent of $\varepsilon$. At this point, standard parabolic interior Schauder estimates ensure the existence of a $T_0>0$ independent of $\varepsilon$, such that $T_{\varepsilon,\max}\ge T_0$ for all sufficiently small $\varepsilon>0$. Meanwhile, on any compact interior set $K\subseteq\Omega_0\times[0,T_0]$, the family of solutions $(u_\varepsilon, z_\varepsilon)$ possesses uniform H\"{o}lder norm bounds. By the Arzelà-Ascoli theorem, there exists a subsequence $\epsilon_j \searrow 0$ such that on any $K\subseteq(0,R]\times(0,T_0)$:
		\begin{align*}
			&(u_{\varepsilon_j},z_{\varepsilon_j}) \rightrightarrows (u,z),\\
			&(\partial_t u_{\varepsilon_j}, \partial_r^i u_{\varepsilon_j}, \partial_r^i z_{\varepsilon_j}) \rightrightarrows (\partial_t u, \partial_r^i u, \partial_r^i z) \quad (i=1,2).
		\end{align*}
		At this time, the subsequence $(u_{\varepsilon_j},z_{\varepsilon_j})$ strictly satisfies the system
		\begin{equation}\label{2.7}
			\left\{
			\begin{array}{l@{\qquad}l}
				u_{\varepsilon_j,t} = r^{1-n}\left(r^{n-1+\beta}(u_{\varepsilon_j}+1)^{m_1-1}u_{\varepsilon_j,r} - r^{n-1}u_{\varepsilon_j}(u_{\varepsilon_j}+1)^{m_2-1}z_{\varepsilon_j,r}\right)_r  \\[2mm]
   \phantom{u_{\varepsilon_j,t} = } + \lambda u_{\varepsilon_j} - \mu u_{\varepsilon_j}^k, & r\in(\varepsilon_j,R),\ t>0,\\[2mm]
				0 = r^{1-n}\left(r^{n-1}z_{\varepsilon_j,r}\right)_r - m_{\varepsilon_j}(t) + f(u_{\varepsilon_j}), & r\in(\varepsilon_j,R),\ t>0,\\[2mm]
				u_{\varepsilon_j,r}(\varepsilon_j,t) = u_{\varepsilon_j,r}(R,t) = 0, & t>0,\\[2mm]
				z_{\varepsilon_j,r}(\varepsilon_j,t) = z_{\varepsilon_j,r}(R,t) = 0, & t>0,\\[2mm]
				\displaystyle\int_{\varepsilon_j}^R z_{\varepsilon_j}(r,t)r^{n-1}\,dr = 0, & t>0,\\[2mm]
				u_{\varepsilon_j}(r,0) = u_0(r), & r\in[\varepsilon_j,R].
			\end{array}
			\right.
		\end{equation}
		Letting $j\rightarrow\infty$ in (2.7), we see that the limit $(u, z)$ satisfies system (2.3) pointwise satisfies system (2.3) pointwise with $u \ge 0$. Its regularity is as follows: Its regularity is as follows:
		\begin{align*}
			&u\in C^0((0,R]\times[0,T_0))\cap C^{2,1}((0,R]\times(0,T_0)),\\
			&z\in C^{2,0}((0,R]\times(0,T_0)).
		\end{align*}
		Integrating the mass identity for $u_{\varepsilon_j}$, namely
		\begin{equation*}
			\frac{d}{dt}\int_{\varepsilon_j}^R u_{\varepsilon_j}(\rho,t)\omega_n\rho^{n-1}\,d\rho = \int_{\varepsilon_j}^R \left(\lambda u_{\varepsilon_j} - \mu u_{\varepsilon_j}^k(\rho,t)\right)\omega_n\rho^{n-1}\,d\rho,
		\end{equation*}
		over $[t_1,t_2]\subset(0,T_0)$ and passing to the limit as $j\to\infty$ via the monotone convergence and Vitali convergence theorems, we obtain the exact mass evolution equation in the whole domain
		\begin{equation*}
			\frac{d}{dt}\int_0^R \rho^{n-1}u(\rho,t)\,d\rho = \int_0^R \left(\lambda\rho^{n-1}u(\rho,t) - \mu\rho^{n-1}u^k(\rho,t)\right)d\rho \quad\text{for all }t\in(0,T_0).
		\end{equation*}
	\end{proof}
	
	To prepare for the parabolic comparison principle essential to our blow-up analysis, we next perform a systematic linearization of the nonlinear operators in the reduced scalar Dirichlet problem \eqref{2.5}.
	
	\begin{lemma}\label{L2.3}
		Suppose $T>0$ and $L>0$. Let the functions $\underline{U},\overline{U}\in C^1([0,L]\times[0,T))$ satisfy
		\begin{equation*}
			\underline{U}_s(s,t)>0 \quad\text{and}\quad \overline{U}_s(s,t)>0 \quad\text{for all }s\in(0,L)\text{ and }t\in(0,T),
		\end{equation*}
		and
		\begin{equation*}
			\underline{U}(\cdot,t)\in W_{\mathrm{loc}}^{2,\infty}((0,L)) \quad\text{and}\quad \overline{U}(\cdot,t)\in W_{\mathrm{loc}}^{2,\infty}((0,L)) \quad\text{for all }t\in(0,T).
		\end{equation*}
		Define
		\begin{equation*}
			H(s,t):=\overline{U}-\underline{U} \quad\text{for all }s\in(0,L)\text{ and }t\in(0,T),
		\end{equation*}
		and
		\begin{align*}
			J := &\, sm(t)\left(\underline{U}_s(n\underline{U}_s+1)^{m_2-1} - \overline{U}_s(n\overline{U}_s+1)^{m_2-1}\right) + \mu n^{k-1}\int_0^s \left(\underline{U}_s^k(\sigma,t) - \overline{U}_s^k(\sigma,t)\right)d\sigma\\
			& + \overline{U}_s(n\overline{U}_s+1)^{m_2-1}\int_0^s f(n\overline{U}_s(\sigma,t))\,d\sigma - \underline{U}_s(n\underline{U}_s+1)^{m_2-1}\int_0^s f(n\underline{U}_s(\sigma,t))\,d\sigma.
		\end{align*}
		Then there exists a function $ \zeta(s,t) \in \big( \min\{\underline{U}_s, \overline{U}_s\}, \max\{\underline{U}_s, \overline{U}_s\} \big)$ such that
		\begin{equation}\label{2.8}
			J = \mathcal{L}_{\mathrm{local}}(s,t)H_s + G(\underline{U}_s)\int_0^s \mathcal{L}_{\mathrm{attr}}(\sigma,t)H_s(\sigma,t)\,d\sigma + \int_0^s \mathcal{L}_{\mathrm{logi}}(\sigma,t)H_s(\sigma,t)\,d\sigma,
		\end{equation}
		where
		\begin{align*}
			&\mathcal{L}_{\mathrm{local}}(s,t) := -sm(t)G'(\zeta(s,t)) + G'(\zeta(s,t))\int_0^s f(n\overline{U}_s(\sigma,t))\,d\sigma,\qquad G(\Upsilon):=\Upsilon(n\Upsilon+1)^{m_2-1},\\
			&\mathcal{L}_{\mathrm{attr}}(\sigma,t) := n\Lambda_1(\sigma,t),\qquad \mathcal{L}_{\mathrm{logi}}(\sigma,t) := -\mu k n^{k-1}\Lambda_2(\sigma,t),
		\end{align*}
		and
		\begin{align*}
			&\Lambda_1(\sigma,t) := \int_0^1 f'\left(\theta n\overline{U}_s(\sigma,t) + (1-\theta)n\underline{U}_s(\sigma,t)\right)d\theta,\\
			&\Lambda_2(\sigma,t) := \int_0^1 \left(\theta\overline{U}_s(\sigma,t) + (1-\theta)\underline{U}_s(\sigma,t)\right)^{k-1}d\theta.
		\end{align*}
	\end{lemma}
	\begin{proof}
		Using the auxiliary function $G(\Upsilon)=\Upsilon(n\Upsilon+1)^{m_2-1}$, we may rewrite $J$ as
			\begin{align}\label{2.9}
				J = &\, sm(t)\left(G(\underline{U}_s)-G(\overline{U}_s)\right) + \mu n^{k-1}\int_0^s \left(\underline{U}_s^k(\sigma,t)-\overline{U}_s^k(\sigma,t)\right)d\sigma \notag\\
				& + G(\overline{U}_s)\int_0^s f(n\overline{U}_s(\sigma,t))\,d\sigma - G(\underline{U}_s)\int_0^s f(n\underline{U}_s(\sigma,t))\,d\sigma.
			\end{align}
		Since
		\begin{equation}\label{2.10}
			\begin{aligned}
				&G(\overline{U}_s)\int_0^s f(n\overline{U}_s(\sigma,t))\,d\sigma - G(\underline{U}_s)\int_0^s f(n\underline{U}_s(\sigma,t))\,d\sigma\\
				&\quad = \left(G(\overline{U}_s)-G(\underline{U}_s)\right)\int_0^s f(n\overline{U}_s(\sigma,t))\,d\sigma + G(\underline{U}_s)\int_0^s \left(f(n\overline{U}_s(\sigma,t))-f(n\underline{U}_s(\sigma,t))\right)d\sigma,
			\end{aligned}
		\end{equation}
		and substituting \eqref{2.10} into \eqref{2.9}, we get
		\begin{equation}\label{2.11}
			\begin{aligned}
				J = &\, sm(t)\left(G(\underline{U}_s)-G(\overline{U}_s)\right) + \left(G(\overline{U}_s)-G(\underline{U}_s)\right)\int_0^s f(n\overline{U}_s(\sigma,t))\,d\sigma\\
				& + G(\underline{U}_s)\int_0^s \left(f(n\overline{U}_s(\sigma,t))-f(n\underline{U}_s(\sigma,t))\right)d\sigma + \mu n^{k-1}\int_0^s \left(\underline{U}_s^k(\sigma,t)-\overline{U}_s^k(\sigma,t)\right)d\sigma.
			\end{aligned}
		\end{equation}
		Recalling $H(s,t)=\overline{U}-\underline{U}$, systematic application of the mean value theorem yields the linearization of all terms
\begin{equation}\label{2.12}
		G(\overline{U}_s)-G(\underline{U}_s) = -\left(G(\underline{U}_s)-G(\overline{U}_s)\right) = G'(\zeta)H_s
	\end{equation}
	for some $\zeta(s,t) \in \big( \min\{\underline{U}_s, \overline{U}_s\}, \max\{\underline{U}_s, \overline{U}_s\} \big)$.
		For $\theta\in[0,1]$, by the mean value theorem for integrals, we obtain
			\begin{align}\label{2.14}
				f(n\overline{U}_s)-f(n\underline{U}_s) &= \int_0^1 f'\left(\theta n\overline{U}_s+(1-\theta)n\underline{U}_s\right)\cdot(n\overline{U}_s-n\underline{U}_s)\,d\theta \notag\\
				&= nH_s\int_0^1 f'\left(\theta n\overline{U}_s+(1-\theta)n\underline{U}_s\right)d\theta \notag\\
				&:= n\Lambda_1 H_s,
			\end{align}
		and
			\begin{align}\label{2.15}
				\underline{U}_s^k-\overline{U}_s^k &= -(\overline{U}_s^k-\underline{U}_s^k) \notag\\
				&= -\int_0^1 k\left(\theta\overline{U}_s+(1-\theta)\underline{U}_s\right)^{k-1}\cdot(\overline{U}_s-\underline{U}_s)\,d\theta \notag\\
				&= -kH_s\int_0^1 \left(\theta\overline{U}_s+(1-\theta)\underline{U}_s\right)^{k-1}d\theta \notag\\
				&:= -kH_s\Lambda_2.
			\end{align}
		Substituting \eqref{2.12}--\eqref{2.15} into \eqref{2.11}, we obtain \eqref{2.8}.
	\end{proof}
	
	For subsequent arguments, the comparison principle for the scalar parabolic equation \eqref{2.5} is crucial to the analysis of blow-up behavior and boundedness.
	
	\begin{lemma}\label{L2.4}
		Assume the hypotheses of Lemma \ref{L2.3} hold. Let $m_1,m_2\in\mathbb{R}$, $k>1$, and $\alpha_1>\alpha_2>0$. Suppose further that $\overline{U}_s,\underline{U}_s\in L^\infty((0,L)\times(0,T))$, $\inf_{(0,L)\times(0,T)}\underline{U}_s>0$, and the nonlocal kernel monotonicity condition holds:
		\begin{equation}\label{2.16}
			G(\underline{U}_s(s,t))\partial_\sigma\mathcal{L}_{\mathrm{attr}}(\sigma,t) + \partial_\sigma\mathcal{L}_{\mathrm{logi}}(\sigma,t) \le 0 \quad \text{for a.e. } 0<\sigma<s<L \text{ and } t\in(0,T).
		\end{equation}
		If $\underline{U}(\cdot,t)\in W_{\mathrm{loc}}^{2,\infty}((0,L))$ and $\overline{U}(\cdot,t)\in W_{\mathrm{loc}}^{2,\infty}((0,L))$ for all $t\in(0,T)$ satisfy
		\begin{align*}
			\underline{U}_t &\le n^2 s^\kappa (n\underline{U}_s+1)^{m_1-1}\underline{U}_{ss} - sm(t)\underline{U}_s(n\underline{U}_s+1)^{m_2-1}\\
			&\quad + \underline{U}_s(n\underline{U}_s+1)^{m_2-1}\int_0^s f(n\underline{U}_s(\sigma,t))\,d\sigma + \lambda\underline{U} - \mu n^{k-1}\int_0^s \underline{U}_s^k(\sigma,t)\,d\sigma
		\end{align*}
		and
		\begin{align*}
			\overline{U}_t &\ge n^2 s^\kappa (n\overline{U}_s+1)^{m_1-1}\overline{U}_{ss} - sm(t)\overline{U}_s(n\overline{U}_s+1)^{m_2-1}\\
			&\quad + \overline{U}_s(n\overline{U}_s+1)^{m_2-1}\int_0^s f(n\overline{U}_s(\sigma,t))\,d\sigma + \lambda\overline{U} - \mu n^{k-1}\int_0^s \overline{U}_s^k(\sigma,t)\,d\sigma
		\end{align*}
		for all $t\in(0,T)$ and a.e. $s\in(0,L)$, and if
		\begin{equation*}
			\underline{U}(0,t)=\overline{U}(0,t)=0 \quad\text{and}\quad \underline{U}(L,t)\le\overline{U}(L,t) \quad\text{for all }t\in(0,T),
		\end{equation*}
		as well as
		\begin{equation*}
			\underline{U}(s,0)\le\overline{U}(s,0) \quad\text{for all }s\in(0,L),
		\end{equation*}
		then
		\begin{equation*}
			\underline{U}(s,t)\le\overline{U}(s,t) \quad\text{for all }s\in[0,L]\text{ and }t\in[0,T).
		\end{equation*}
	\end{lemma}
	\begin{proof}
		Since $\overline{U}(s,t)-\underline{U}(s,t)=H(s,t)$ in Lemma \ref{L2.3}, we have
		\begin{align*}
			H_t &= \overline{U}_t - \underline{U}_t\\
			&\ge n^2 s^{\kappa}\left((n\overline{U}_s+1)^{m_1-1}H_{ss} + \left((n\overline{U}_s+1)^{m_1-1}-(n\underline{U}_s+1)^{m_1-1}\right)\underline{U}_{ss}\right)\\
			&\quad + sm(t)\left(\underline{U}_s(n\underline{U}_s+1)^{m_2-1}-\overline{U}_s(n\overline{U}_s+1)^{m_2-1}\right)\\
			&\quad + \mu n^{k-1}\int_0^s \left(\underline{U}_s^k(\sigma,t)-\overline{U}_s^k(\sigma,t)\right)d\sigma + \overline{U}_s(n\overline{U}_s+1)^{m_2-1}\int_0^s f(n\overline{U}_s(\sigma,t))\,d\sigma\\
			&\quad - \underline{U}_s(n\underline{U}_s+1)^{m_2-1}\int_0^s f(n\underline{U}_s(\sigma,t))\,d\sigma + \lambda H\\
			&= n^2 s^{\kappa}(n\overline{U}_s+1)^{m_1-1}H_{ss} + n^2 s^{\kappa}(m_1-1)n(n\zeta_1+1)^{m_1-2}\underline{U}_{ss}H_s\\
			&\quad + sm(t)\left(\underline{U}_s(n\underline{U}_s+1)^{m_2-1}-\overline{U}_s(n\overline{U}_s+1)^{m_2-1}\right)\\
			&\quad + \mu n^{k-1}\int_0^s \left(\underline{U}_s^k(\sigma,t)-\overline{U}_s^k(\sigma,t)\right)d\sigma + \overline{U}_s(n\overline{U}_s+1)^{m_2-1}\int_0^s f(n\overline{U}_s(\sigma,t))\,d\sigma\\
			&\quad - \underline{U}_s(n\underline{U}_s+1)^{m_2-1}\int_0^s f(n\underline{U}_s(\sigma,t))\,d\sigma + \lambda H\\
			&= n^2 s^{\kappa}A_1(s,t)H_{ss} + \tilde{\mathcal{L}}_{\mathrm{local}}(s,t)H_s + \int_0^s A_2(s,t)\mathcal{L}_{\mathrm{attr}}(\sigma,t)H_s(\sigma,t)\,d\sigma\\
			&\quad + \int_0^s \mathcal{L}_{\mathrm{logi}}(\sigma,t)H_s(\sigma,t)\,d\sigma + \lambda H\\
			&:= n^2 s^{\kappa}A_1(s,t)H_{ss} + \tilde{\mathcal{L}}_{\mathrm{local}}(s,t)H_s + \int_0^s \mathcal{K}(s,\sigma,t)H_s(\sigma,t)\,d\sigma + \lambda H
		\end{align*}
		for all $t\in(0,T)$ and a.e. $s\in(0,L)$, where
		\begin{align*}
			&A_1(s,t):=(n\overline{U}_s+1)^{m_1-1}>0,\qquad A_2(s,t):=\underline{U}_s(n\underline{U}_s+1)^{m_2-1}=G(\underline{U}_s(s,t))>0,\\
			&\tilde{\mathcal{L}}_{\mathrm{local}}(s,t):=\mathcal{L}_{\mathrm{local}}(s,t) + n^3 s^{\kappa }(m_1-1)(n\zeta_1+1)^{m_1-2}\underline{U}_{ss}
		\end{align*}
for $ \zeta_1(s,t) \in \big( \min\{\underline{U}_s, \overline{U}_s\}, \max\{\underline{U}_s, \overline{U}_s\} \big)$,
		and
		\begin{equation*}
			\mathcal{K}(s,\sigma,t):=A_2(s,t)\mathcal{L}_{\mathrm{attr}}(\sigma,t) + \mathcal{L}_{\mathrm{logi}}(\sigma,t).
		\end{equation*}
		Fix $\hat{T}\in(0,T)$, denote
		\begin{equation*}
			\gamma_0 = \gamma_0(\hat{T})= \sup_{(s,t)\in(0,L)\times(0,\hat{T})}\left[\lambda + |\mathcal{K}(s,0,t)|\right] + 1 < \infty,
		\end{equation*}
		and $H_{\varepsilon_*}(s,t):=H(s,t)+\varepsilon_* e^{\gamma_0 t}$ for arbitrary $\varepsilon_*>0$, then there exists a null set $N \subset (0,L)$ such that for all $t \in (0,T)$ and $s \in (0,L) \setminus N$,
		\begin{equation}\label{2.18}
			\begin{aligned}
				(H_{\varepsilon_*})_t &= H_t + \varepsilon_*\gamma_0 e^{\gamma_0 t}\\
				&\ge n^2 s^{\kappa }A_1(s,t)H_{ss} + \tilde{\mathcal{L}}_{\mathrm{local}}(s,t)H_s(s,t) + \int_0^s \mathcal{K}(s,\sigma,t)H_s(\sigma,t)\,d\sigma + \lambda H + \varepsilon_*\gamma_0 e^{\gamma_0 t}.
			\end{aligned}
		\end{equation}
		We deduce that
		\begin{equation}\label{2.19}
			H_{\varepsilon_*} = H + \varepsilon_* e^{\gamma_0 t} \ge 0 \quad\text{for all }s\in[0,L]\text{ and }t\in[0,\hat{T}].
		\end{equation}
		Suppose, by contradiction, that $\min_{(s,t)\in[0,L]\times[0,\hat{T}]} H_{\varepsilon_*}(s,t) < 0$. Since
		\begin{equation*}
			H_{\varepsilon_*}(s,0)\ge\varepsilon_*>0,\qquad H_{\varepsilon_*}(0,t)=\varepsilon_* e^{\gamma_0 t}>0,\qquad\text{and}\qquad H_{\varepsilon_*}(L,t)\ge\varepsilon_* e^{\gamma_0 t}>0,
		\end{equation*}
		the first crossing time
		\begin{equation*}
			t_0 := \inf\left\{t\in(0,\hat{T}] \;\middle|\; \exists s\in(0,L)\text{ such that }H_{\varepsilon_*}(s,t)<0\right\}
		\end{equation*}
		is well-defined, and there exists an interior point $s_0\in(0,L)$ such that $H_{\varepsilon_*}(\sigma,t_0)\ge 0$ for all $\sigma\in[0,L]$ and $H_{\varepsilon_*}(s_0,t_0)=0$. Consequently, at $(s_0,t_0)$, we have
		\begin{equation*}
			H(s_0,t_0)=-\eta,\qquad H_s(s_0,t_0)=0,\qquad H_{ss}(s_0,t_0)\ge 0,\qquad (H_{\varepsilon_*})_t(s_0,t_0)\le 0,
		\end{equation*}
		where $\eta:=\varepsilon_* e^{\gamma_0 t_0}>0$, and $H(\sigma,t_0)\ge -\eta$ for all $\sigma\in[0,s_0]$. Utilizing the boundary condition $H(0,t_0)=0$ and the monotonicity $\partial_\sigma\mathcal{K}(s_0,\sigma,t_0)\le 0$ assumed in \eqref{2.16}, we integrate by parts over $[0,s_0]$ to obtain
		\begin{align*}
			\int_0^{s_0} \mathcal{K}(s_0,\sigma,t_0)H_s(\sigma,t_0)\,d\sigma &= \mathcal{K}(s_0,s_0,t_0)H(s_0,t_0) - \mathcal{K}(s_0,0,t_0)H(0,t_0) \\
   &\quad - \int_0^{s_0} \partial_\sigma\mathcal{K}(s_0,\sigma,t_0)H(\sigma,t_0)\,d\sigma \\
			&\ge -\eta\mathcal{K}(s_0,s_0,t_0) + \eta\int_0^{s_0} \partial_\sigma\mathcal{K}(s_0,\sigma,t_0)\,d\sigma\\
			&= -\eta\mathcal{K}(s_0,0,t_0).
		\end{align*}
		Substituting this estimate along with $H_s(s_0,t_0)=0$, $H_{ss}(s_0,t_0)\ge 0$, and $A_1(s_0,t_0)>0$ into \eqref{2.18} for $H$ at $(s_0,t_0)$ yields
		\begin{equation*}
			(H_{\varepsilon_*})_t(s_0,t_0) = H_t(s_0,t_0) + \gamma_0\eta \ge \left[\gamma_0 - \lambda - \mathcal{K}(s_0,0,t_0)\right]\eta > 0,
		\end{equation*}
		which strictly contradicts $(H_{\varepsilon_*})_t(s_0,t_0)\le 0$. Thus, \eqref{2.19} holds. Letting $\varepsilon_*\searrow 0$ and $\hat{T}\nearrow T$ completes the proof.
	\end{proof}
	
	Having established the nonlocal parabolic comparison principle in Lemma \ref{L2.4}, our next step toward proving Theorem \ref{Th1.2} is to construct an explicit time-dependent subsolution for the reduced problem \eqref{2.5} that exhibits finite-time gradient blow-up at the origin.
	
	\section{Finite-time blow-up via dynamic self-similar subsolutions}
	
	To establish finite-time blow-up for the reduced system \eqref{2.5} under \eqref{1.6}, standard static comparison methods fail due to geometric boundary conflicts and scaling mismatches with the logistic source. Instead, we construct a time-dependent, self-similar subsolution on $[0,R^n]$. By dynamically shrinking its spatial support while its amplitude diverges, the nonlinear chemotaxis effectively dominates both degenerate diffusion and logistic consumption. Throughout this section, let $T>0$ be the anticipated blow-up time and define the backward-time variable $\tau:=T-t\in(0,T]$. Our analysis is restricted to the punctured domain $s\in(0,R^n]$, where all differential inequalities are enforced pointwise only for $s>0$.
	
	Before explicitly constructing the dynamic subsolution, it is essential to first establish a uniform upper bound for the nonlocal mass term $m(t)$, which is crucial for controlling the nonlocal perturbation terms in the subsequent pointwise estimates.
	
\begin{lemma}\label{L3.1}
	Suppose that $n\ge 1$, $R>0$, $k>1$, $0<\alpha_2<\alpha_1\le 1$, and $\chi,\xi>0$. If $u_0$ satisfies \eqref{1.4} and \eqref{1.5}, and $m(t)$ is defined in \eqref{2.1}, then for any $T\in(0,1]$ there exists a positive constant $C_0$, independent of $\mu$ and $T$, such that
	\begin{equation}\label{3.1}
		|m(t)| \le C_0 \quad\text{for all }t\in(0,\min\{T,T_{\max}\}).
	\end{equation}
\end{lemma}

\begin{proof}
	By Lemma \ref{L2.2} and the non-negativity $u\ge 0$, the total mass $M(t):=\int_{\Omega} u(x,t)\,dx$ satisfies
	\begin{equation*}
		M'(t) = \int_{\Omega}\left(\lambda u - \mu u^k\right)dx \le \lambda M(t) \quad\text{for all }t\in(0,T_{\max}).
	\end{equation*}
	Integrating this differential inequality over $(0,t)$ yields, for any $T\in(0,1]$ and all $t\in(0,\min\{T,T_{\max}\})$, a uniform upper bound independent of $\mu>0$:
	\begin{equation}\label{3.2}
		M(t) \le M_0 e^{\lambda t} \le M_0 e^{\lambda} =: M_{\max},
	\end{equation}
	where $M_0:=\int_{\Omega} u_0(x)\,dx$.

	Recalling the definition of $m(t)$ in \eqref{2.1}, we have
	\begin{equation*}
		|m(t)| = \left|\frac{\chi}{|\Omega|}\int_{\Omega} u^{\alpha_1}\,dx - \frac{\xi}{|\Omega|}\int_{\Omega} u^{\alpha_2}\,dx\right|
		\le \frac{\chi}{|\Omega|}\int_{\Omega} u^{\alpha_1}\,dx + \frac{\xi}{|\Omega|}\int_{\Omega} u^{\alpha_2}\,dx.
	\end{equation*}
	Since $0<\alpha_2<\alpha_1\le 1$ and $u\ge 0$, the elementary inequality $u^{\alpha_i}\le u+1$ holds pointwise for $i=1,2$. Applying this estimate together with \eqref{3.2}, we obtain
	\begin{equation*}
		|m(t)| \le \frac{\chi+\xi}{|\Omega|}\left(\int_{\Omega} u(x,t)\,dx + |\Omega|\right)
		\le \frac{\chi+\xi}{|\Omega|}(M_{\max}+|\Omega|) =: C_0
	\end{equation*}
	for all $t\in(0,\min\{T,T_{\max}\})$. Since $M_{\max}$ and $|\Omega|$ depend only on $u_0$, $\lambda$, and $\Omega$ (and are independent of $t$, $T$, and $\mu$), \eqref{3.1} follows immediately.
\end{proof}
	
	With the uniform boundedness of the nonlocal mass term at hand, we are now positioned to construct the dynamic self-similar subsolution and rigorously verify that it acts as a strict lower barrier for the reduced parabolic operator.
	
\begin{lemma}\label{L3.2}
		Assume that the parameters satisfy \eqref{1.6}. Then there exists $T^*>0$ such that for every $T\in(0,T^*]$, one can construct a non-negative function $\underline{U}\in C^\infty([0,R^n]\times[0,T))$ satisfying $\underline{U}(0,t)=0$ and
		\begin{equation}\label{3.3}
			\begin{aligned}
				\partial_t\underline{U}(s,t) &\le n^2 s^{\kappa}(n\underline{U}_s+1)^{m_1-1}\underline{U}_{ss} - sm(t)\underline{U}_s(n\underline{U}_s+1)^{m_2-1}\\
				&\quad + \underline{U}_s(n\underline{U}_s+1)^{m_2-1}\int_0^s \left(\chi(n\underline{U}_s)^{\alpha_1} - \xi(n\underline{U}_s)^{\alpha_2}\right)d\sigma\\
				&\quad - \mu n^{k-1}\int_0^s \underline{U}_s^k\,d\sigma + \lambda\underline{U} := \mathcal{L}[\underline{U}](s,t)
			\end{aligned}
		\end{equation}
		for all $t\in(0,T)$ and $s\in(0,R^n)$. Moreover, the spatial derivative at the origin diverges as $t\nearrow T$:
		\begin{equation*}
			\lim_{t\nearrow T}\underline{U}_s(0,t) = +\infty.
		\end{equation*}
	\end{lemma}
\begin{proof}
		We choose two different positive constants $\tilde{\nu},q$ and define the scaling exponent
		\begin{equation}\label{3.4}
			\delta := q-\tilde{\nu} = \frac{1}{m_2+\alpha_1-1}.
		\end{equation}
		This algebraic relation directly implies
		\begin{equation}\label{3.5}
			1-\tilde{\nu}+q = 1+\delta = \frac{m_2+\alpha_1}{m_2+\alpha_1-1} = (m_2+\alpha_1)\delta.
		\end{equation}
		Subsequently, \eqref{1.6} ensures the existence of $\tilde{\nu}$ satisfying
		\begin{equation*}
			\begin{cases}
				\tilde{\nu}\in\left(0,\dfrac{\delta(\kappa-\max\{m_1,1\}-1)+1}{2-\kappa}\right), & \text{if }0<\beta<2,\\[2mm]
				\tilde{\nu}\in(0,+\infty), & \text{if }\beta\ge 2,
			\end{cases}
		\end{equation*}
		such that
		\begin{equation}\label{3.6}
			\tilde{\nu}(\kappa-2) + \delta(\kappa-\max\{m_1,1\}-1) + 1 > 0, \quad\text{where }\kappa:=2-\frac{2}{n}+\frac{\beta}{n}>1.
		\end{equation}
		We define the globally positive self-similar subsolution as
		\begin{equation}\label{3.7}
			\underline{U}(s,t) := \tau^{\tilde{\nu}}\frac{C}{\gamma-1}\left(1-\frac{1}{(1+y)^{\gamma-1}}\right),
		\end{equation}
		for all $s\in(0,R^n)$ and $t\in(0,T)$, where $y=s\tau^{-q}=s(T-t)^{-q}$, $C$ denotes a positive constant, and $\gamma>\max\left\{1,\kappa-1,\frac{\kappa-1}{\max\{m_1,1\}},\frac{1}{m_2},\frac{1}{\alpha_2},\frac{1}{k}\right\}$. Then we have
		\begin{equation}\label{3.8}
			\partial_t\underline{U} = -\tilde{\nu}\tau^{\tilde{\nu}-1}\frac{C}{\gamma-1}\left(1-\frac{1}{(1+y)^{\gamma-1}}\right) + q\tau^{\tilde{\nu}-1}y\frac{C}{(1+y)^\gamma},
		\end{equation}
		and
\begin{equation}\label{3.9}
\left\{
\begin{aligned}
\underline{U}_s &= C\tau^{\tilde{\nu}-q}(1+y)^{-\gamma} = C\tau^{-\delta}(1+y)^{-\gamma},\\
\underline{U}_{ss} &= -C\gamma\tau^{\tilde{\nu}-2q}(1+y)^{-(\gamma+1)} = -C\gamma\tau^{-(\delta+q)}(1+y)^{-(\gamma+1)}.
\end{aligned}
\right.
\end{equation}
		Using \eqref{3.7}, \eqref{3.9} and the transformation $d\sigma=\tau^q d\eta$ combined with Lemma \ref{L3.1}, we obtain
		\begin{align*}
			\mathcal{L}[\underline{U}] &\ge n^2 s^\kappa(n\underline{U}_s+1)^{m_1-1}\underline{U}_{ss} - sC_0\underline{U}_s(n\underline{U}_s+1)^{m_2-1}\\
			&\quad + \underline{U}_s(n\underline{U}_s+1)^{m_2-1}\int_0^s \left(\chi(n\underline{U}_s)^{\alpha_1} - \xi(n\underline{U}_s)^{\alpha_2}\right)d\sigma\\
			&\quad - \mu n^{k-1}\int_0^s \underline{U}_s^k\,d\sigma + \lambda\underline{U}\\
			&= -n^2 C\gamma y^\kappa\tau^{\kappa q-(\delta+q)}(1+y)^{-(\gamma+1)}\left(nC\tau^{-\delta}(1+y)^{-\gamma}+1\right)^{m_1-1}\\
			&\quad - C_0 Cy\tau^{q-\delta}(1+y)^{-\gamma}\left(nC\tau^{-\delta}(1+y)^{-\gamma}+1\right)^{m_2-1}\\
			&\quad + \chi n^{\alpha_1}C^{\alpha_1+1}\tau^{q-\delta-\delta\alpha_1}(1+y)^{-\gamma}\left(nC\tau^{-\delta}(1+y)^{-\gamma}+1\right)^{m_2-1}\int_0^y (1+\eta)^{-\gamma\alpha_1}d\eta\\
			&\quad - \xi n^{\alpha_2} C^{\alpha_2+1}\tau^{q-\delta-\alpha_2\delta}(1+y)^{-\gamma}\left(nC\tau^{-\delta}(1+y)^{-\gamma}+1\right)^{m_2-1}\int_0^y (1+\eta)^{-\gamma\alpha_2}d\eta\\
			&\quad - \mu n^{k-1}C^k\tau^{q-\delta k}\int_0^y (1+\eta)^{-\gamma k}d\eta + \frac{\lambda C}{\gamma-1}\tau^{\tilde{\nu}}\left(1-(1+y)^{1-\gamma}\right)\\
			&:= I_1 + I_2 + I_3 + I_4 + I_5 + I_6.
		\end{align*}
		To strictly estimate $I_i$ $(i=1,\dots,6)$ over the whole spatial domain, we set $X(y,\tau):=nC\tau^{-\delta}(1+y)^{-\gamma}>0$. For any $p\in\mathbb{R}$ and all $X>0$, elementary calculus yields the global upper bound
		\begin{equation}\label{3.10}
			(X+1)^p \le
			\begin{cases}
				\min\{1, X^p\}, & \text{if }p\le 0,\\
				2^p(X^p+1), & \text{if }p>0,
			\end{cases}
		\end{equation}
		which implies both $(X+1)^p \le 2^{\max\{p,0\}}(X^p+1)$ and $(X+1)^p \le 2^{\max\{p,0\}}(X^{\max\{p,0\}}+1)$ for all $p\in\mathbb{R}$ and $X>0$. On the other hand, for $p=m_2-1$, whenever $X\ge 1$, we have $X+1\le 2X$, which yields the lower bound
		\begin{equation}\label{3.11}
			(X+1)^{m_2-1} \ge c_{m_2}X^{m_2-1},
		\end{equation}
		where $c_{m_2}:=\min\{1,2^{m_2-1}\}>0$. Before partitioning the spatial domain, we first fix the spatial threshold $y_1\ge 1$ according to the time derivative $\partial_t\underline{U}$. Multiplying both sides of \eqref{3.8} by $\tau^{1-\tilde{\nu}}$ gives
		\begin{equation}\label{3.12}
			\tau^{1-\tilde{\nu}}\partial_t\underline{U} = -\frac{\tilde{\nu} C}{\gamma-1}\left(1-\frac{1}{(1+y)^{\gamma-1}}\right) + \frac{qCy}{(1+y)^\gamma}.
		\end{equation}
		Since $\gamma>1$, we have $(1+y)^{1-\gamma}\to 0$ and $y(1+y)^{-\gamma}\le(1+y)^{1-\gamma}\to 0$ as $y\to+\infty$. Therefore, we obtain $y_1\ge 1$ depending only on $\tilde{\nu},q,\gamma$ and completely independent of $C$ and $T$, such that for all $y\ge y_1$,
		\begin{equation*}
			1-\frac{1}{(1+y)^{\gamma-1}} \ge \frac{3}{4} \quad\text{and}\quad \frac{qy}{(1+y)^\gamma} \le \frac{\tilde{\nu}}{4(\gamma-1)}.
		\end{equation*}
		This immediately guarantees that in the far-field region
		\begin{equation}\label{3.13}
			\tau^{1-\tilde{\nu}}\partial_t\underline{U} \le -\frac{\tilde{\nu} C}{2(\gamma-1)} < 0, \quad \forall y\ge y_1.
		\end{equation}
		Meanwhile, in the near-core region $0\le y<y_1$, using
		\begin{equation*}
			1-(1+y)^{1-\gamma} = (\gamma-1)\int_0^y (1+\eta)^{-\gamma}d\eta \ge (\gamma-1)y(1+y)^{-\gamma}
		\end{equation*}
		and \eqref{3.4}, it follows from \eqref{3.12} that
		\begin{equation}\label{3.14}
			\tau^{1-\tilde{\nu}}\partial_t\underline{U} \le -\tilde{\nu} C\frac{y}{(1+y)^\gamma} + qC\frac{y}{(1+y)^\gamma} = \delta C\frac{y}{(1+y)^\gamma} \le \delta Cy, \quad \forall 0\le y<y_1.
		\end{equation}
		After fixing $y_1\ge 1$, we choose the amplitude constant $C$ satisfying
		\begin{equation}\label{3.15}
			C \ge C^* := \left(\frac{4\delta(1+y_1)^{\gamma(m_2+\alpha_1)}}{c_{m_2}\chi n^{m_2+\alpha_1-1}}\right)^{\frac{1}{m_2+\alpha_1-1}} > 0.
		\end{equation}
		Next, we divide the domain into two regions to verify inequality \eqref{3.3}.
		
		\medskip
		\textbf{Case 1: The near-core region $0\le y<y_1$.}
		
		When $0\le y<y_1$, since $C\ge C^*$ and $y_1$ are fixed, there exists a sufficiently small $\tau_1\in(0,1)$ such that
		\begin{equation*}
			X(y,\tau) = nC\tau^{-\delta}(1+y)^{-\gamma} \ge nC\tau_1^{-\delta}(1+y_1)^{-\gamma} \ge 1 \quad\text{for all }\tau\in(0,\tau_1].
		\end{equation*}
		Therefore, for any $p\in\mathbb{R}$ and $X\ge 1$, we have $X^p+1\le 2X^p$ $(p\in\mathbb{R}^+)$, so \eqref{3.10} simplifies on $[0,y_1)$ to $(X+1)^p\le C_p X^p$, where $C_p:=\max\{1,2^{p+1}\}$.
Applying the lower bound \eqref{3.11} to $I_3$, the upper bound \eqref{3.10} to $I_1,I_2,I_4$, and dropping the non-negative term $I_6=\frac{\lambda C}{\gamma-1}\tau^{\tilde{\nu}}(1-(1+y)^{1-\gamma})\ge 0$, we obtain
		\begin{align*}
			\tau^{1-\tilde{\nu}}\mathcal{L}[\underline{U}] &\ge -C_{m_1-1}n^{m_1+1}C^{m_1}\gamma y^\kappa\tau^{1-\tilde{\nu}+(\kappa-1)q-\delta m_1}(1+y)^{-\gamma m_1-1}\\
			&\quad - C_{m_2-1}C_0 n^{m_2-1}C^{m_2}y\tau^{1-\tilde{\nu}+q-\delta m_2}(1+y)^{-\gamma m_2}\\
			&\quad + c_{m_2}\chi n^{m_2+\alpha_1-1}C^{m_2+\alpha_1}\tau^{1-\tilde{\nu}+q-\delta(m_2+\alpha_1)}(1+y)^{-\gamma m_2}\int_0^y (1+\eta)^{-\gamma\alpha_1}d\eta\\
			&\quad - C_{m_2-1}\xi n^{m_2+\alpha_2-1}C^{m_2+\alpha_2}\tau^{1-\tilde{\nu}+q-\delta(m_2+\alpha_2)}(1+y)^{-\gamma m_2}\int_0^y (1+\eta)^{-\gamma\alpha_2}d\eta\\
			&\quad - \mu n^{k-1}C^k\tau^{1-\tilde{\nu}+q-\delta k}\int_0^y (1+\eta)^{-\gamma k}d\eta\\
			&=: J_1 + J_2 + J_3 + J_4 + J_5
		\end{align*}
		for all $0\le y<y_1$ and $\tau\in(0,\tau_1]$.
		Recalling $1-\tilde{\nu}+q=(m_2+\alpha_1)\delta$ in \eqref{3.5} and $\kappa>1$, for $0\le y<y_1$, $J_3$ satisfies
		\begin{equation*}
			J_3 \ge c_{m_2}\chi n^{m_2+\alpha_1-1}C^{m_2+\alpha_1}(1+y_1)^{-\gamma(m_2+\alpha_1)}y \ge 4\delta Cy,
		\end{equation*}
		where the last inequality is guaranteed by $C\ge C^*$ in \eqref{3.15}. For the negative perturbation terms, using $0\le y<y_1$, $(1+y)^{-1}\le 1$, $y^\kappa\le y_1^{\kappa-1}y$ and $\int_0^y (1+\eta)^{-p}d\eta\le y$ $(p>0)$, we deduce
		\begin{equation*}
			|J_1| \le C_{m_1-1}n^{m_1+1}C^{m_1}\gamma y_1^{\kappa-1}\tilde{\Xi}\tau^{\theta_1}y,
		\end{equation*}
		where $\tilde{\Xi}=\max\{1,(1+y_1)^{-\gamma m_1-1}\}$,
		\begin{align*}
			|J_2| &\le C_{m_2-1}C_0 n^{m_2-1}C^{m_2}\tau^{\theta_2}y,\\
			|J_4| &\le C_{m_2-1}\xi n^{m_2+\alpha_2-1}C^{m_2+\alpha_2}\tau^{\theta_3}y,\\
			|J_5| &\le \mu n^{k-1}C^k\tau^{\theta_4}y,
		\end{align*}
		where the temporal exponents are respectively
		\begin{align*}
			\theta_1 &:= \tilde{\nu}(\kappa-2) + \delta(\kappa-m_1-1) + 1 > 0,\qquad \theta_2 := \delta\alpha_1 > 0,\\
			\theta_3 &:= \delta(\alpha_1-\alpha_2) > 0,\qquad \theta_4 := \delta(m_2+\alpha_1-k) > 0.
		\end{align*}
		Since $\theta_1,\theta_2,\theta_3,\theta_4>0$ by \eqref{3.6} and \eqref{1.6}, we can choose a sufficiently small $\tau_2\in(0,\tau_1]$ such that for all $\tau\in(0,\tau_2]$ and $0\le y<y_1$,
		\begin{equation*}
			|J_1| + |J_2| + |J_4| + |J_5| \le 2\delta Cy.
		\end{equation*}
		Combining this with $J_3\ge 4\delta Cy$ and \eqref{3.14} yields
		\begin{equation*}
			\tau^{1-\tilde{\nu}}\mathcal{L}[\underline{U}] \ge 2\delta Cy \ge \delta Cy \ge \tau^{1-\tilde{\nu}}\partial_t\underline{U} \quad (\forall 0\le y<y_1,\ \tau\in(0,\tau_2]).
		\end{equation*}
		
		\textbf{Case 2: The far-field region $y\ge y_1$.}
		
		In the far-field region $y\ge y_1\ge 1$, as $y\to R^n\tau^{-q}$, the argument $X(y,\tau)=nC\tau^{-\delta}(1+y)^{-\gamma}$ may become arbitrarily small. Dropping the non-negative terms $I_3\ge 0$ and $I_6\ge 0$, and applying \eqref{3.10} for all $X>0$ and $p\in\mathbb{R}$, we use the unified bounds $(X+1)^{m_1-1}\le 2^{\max\{m_1-1,0\}}(X^{\max\{m_1-1,0\}}+1)$ and $(X+1)^{m_2-1}\le 2^{\max\{m_2-1,0\}}(X^{m_2-1}+1)$. Using $1+y>y\ge y_1$, $\gamma>\max\left\{1,\kappa-1,\frac{\kappa-1}{\max\{m_1,1\}},\frac{1}{m_2},\frac{1}{\alpha_2},\frac{1}{k}\right\}$, and the convergent improper integrals
		\begin{equation*}
			\int_0^y (1+\eta)^{-\gamma\alpha_2}d\eta \le \int_0^\infty (1+\eta)^{-\gamma\alpha_2}d\eta = \frac{1}{\gamma\alpha_2-1},\qquad \int_0^y (1+\eta)^{-\gamma k}d\eta \le \frac{1}{\gamma k-1},
		\end{equation*}
		we estimate each negative term multiplied by $\tau^{1-\tilde{\nu}}$ as follows
		\begin{align*}
			\tau^{1-\tilde{\nu}}|I_1| &\le 2^{\max\{m_1-1,0\}}n^2 C\gamma y^\kappa(1+y)^{-\gamma-1}\tau^{1-\tilde{\nu}+\kappa q-\delta-q}\\
			&\quad \times\left((nC)^{\max\{m_1-1,0\}}\tau^{-\delta\max\{m_1-1,0\}}(1+y)^{-\gamma\max\{m_1-1,0\}}+1\right)\\
			&\le 2^{\max\{m_1-1,0\}}\gamma\Big(n^{\max\{m_1,1\}+1}C^{\max\{m_1,1\}}y_1^{\kappa-\gamma\max\{m_1,1\}-1}\tau^{\tilde{\theta}_1} + n^2 Cy_1^{\kappa-\gamma-1}\tau^{\theta_1'}\Big) := M_1(\tau),
		\end{align*}
		where we used $\kappa-\gamma\max\{m_1,1\}-1<0$, $\kappa-\gamma-1<0$, and the temporal exponents satisfy $\tilde{\theta}_1:=\tilde{\nu}(\kappa-2)+\delta(\kappa-\max\{m_1,1\}-1)+1>0$ and $\theta_1':=\tilde{\nu}(\kappa-2)+\delta(\kappa-2)+1>0$ by \eqref{3.6};
		\begin{align*}
			\tau^{1-\tilde{\nu}}|I_2| &\le 2^{\max\{m_2-1,0\}}C_0 Cy(1+y)^{-\gamma}\tau^{1-\tilde{\nu}+q-\delta}\left((nC)^{m_2-1}\tau^{-\delta(m_2-1)}(1+y)^{-\gamma(m_2-1)}+1\right)\\
			&\le 2^{\max\{m_2-1,0\}}C_0\left(n^{m_2-1}C^{m_2}y_1^{1-\gamma m_2}\tau^{\theta_2} + Cy_1^{1-\gamma}\tau^{\theta_2'}\right) := M_2(\tau),
		\end{align*}
		where $1-\gamma m_2<0$, $1-\gamma<0$, and $\theta_2':=\delta(m_2+\alpha_1-1)=1>0$;
		\begin{align*}
			\tau^{1-\tilde{\nu}}|I_4| &\le \frac{2^{\max\{m_2-1,0\}}\xi n^{\alpha_2} C^{\alpha_2+1}}{\gamma\alpha_2-1}(1+y)^{-\gamma}\tau^{1-\tilde{\nu}+q-\delta(1+\alpha_2)}\left((nC)^{m_2-1}\tau^{-\delta(m_2-1)}(1+y)^{-\gamma(m_2-1)}+1\right)\\
			&\le \frac{2^{\max\{m_2-1,0\}}\xi}{\gamma\alpha_2-1}\left(n^{m_2+\alpha_2-1}C^{m_2+\alpha_2}y_1^{-\gamma m_2}\tau^{\theta_3} + n^{\alpha_2} C^{\alpha_2+1}y_1^{-\gamma}\tau^{\theta_3'}\right) := M_3(\tau),
		\end{align*}
		where the remainder temporal exponent satisfies $\theta_3':=\delta(m_2+\alpha_1-1-\alpha_2)>0$ by \eqref{1.6}. For the logistic damping term $\tau^{1-\tilde{\nu}}|I_5|$, we have
		\begin{equation*}
			\tau^{1-\tilde{\nu}}|I_5| \le \frac{\mu n^{k-1}C^k}{\gamma k-1}\tau^{\theta_4} := M_4(\tau).
		\end{equation*}
		Since $y_1\ge 1$ and $C\ge C^*$ are fixed, and all temporal exponents $\tilde{\theta}_1,\theta_1',\theta_2,\theta_2',\theta_3,\theta_3',\theta_4$ are strictly positive, we have $\lim_{\tau\to 0^+}\sum_{j=1}^4 M_j(\tau)=0$. Therefore, there exists $T^* \in \left(0,\min\left\{\tau_2,\left(\frac{R^n}{y_1}\right)^{\frac{1}{q}}\right\}\right]$ such that for all $\tau\in(0,T^*]$,
		\begin{equation*}
			\sum_{j=1}^4 M_j(\tau) \le \frac{\tilde{\nu} C}{2(\gamma-1)}.
		\end{equation*}
		Combining this bound with \eqref{3.13} and $I_3,I_6\ge 0$, we deduce that for all $y\ge y_1$ and $\tau\in(0,T^*]$,
		\begin{equation*}
			\tau^{1-\tilde{\nu}}\mathcal{L}[\underline{U}] \ge -\sum_{j=1}^4 M_j(\tau) \ge -\frac{\tilde{\nu} C}{2(\gamma-1)} \ge \tau^{1-\tilde{\nu}}\partial_t\underline{U}.
		\end{equation*}
		In summary, whenever $T\in(0,T^*]$, inequality \eqref{3.3} holds pointwise for all $s\in(0,R^n)$ and $t\in(0,T)$. Finally, evaluating the spatial derivative \eqref{3.9} at the origin $s=0$ yields $\underline{U}_s(0,t)=C(T-t)^{-\delta}$, which ensures $\lim_{t\nearrow T}\underline{U}_s(0,t)=+\infty$, and completes the proof.
	\end{proof}
	
	With the dynamically shrinking subsolution established in Lemma \ref{L3.2}, we now invoke the parabolic comparison principle to transfer this gradient blow-up to the actual solution of \eqref{2.5}.
	
	\begin{lemma}\label{L3.3}
		Assume hypothesis \eqref{1.6} holds, and let $T\in(0,T^*]$ be the target blow-up time from Lemma \ref{L3.2}, with $k>1$ and $ 0 < \alpha_2 < 1 \le \alpha_1$. Suppose $U_0(s)$ satisfies
		\begin{equation}\label{3.16}
			U_0(s) \ge \underline{U}(s,0) \quad\text{for all }s\in[0,R^n].
		\end{equation}
		Then for any sufficiently small $\mu>0$, the classical solution $U(s,t)$ of system \eqref{2.5} blows up at or before time $T$.
	\end{lemma}
\begin{proof}
	Fix an arbitrary constant $M>0$. Choose an auxiliary time $T_1\in(0,T)$ sufficiently close to $T$, depending only on $C, T, \delta$, and $M$ (and independent of $\mu$ and $U$), such that
	\begin{equation*}
		C(T-T_1)^{-\delta} > M,
	\end{equation*}
	where $C>0$ and $\delta=\frac{1}{m_2+\alpha_1-1}>0$ are the constants from Lemma \ref{L3.2}. The dynamically shrinking subsolution
	\begin{equation*}
		\underline{U}(s,t) = \frac{C\tau^{\tilde{\nu}}}{\gamma-1}\left(1-\frac{1}{(1+y)^{\gamma-1}}\right), \qquad \tau=T-t,
	\end{equation*}
	constructed in Lemma \ref{L3.2} is smooth on $[0,R^n]\times[0,T_1]$ since $\tau=T-t\ge T-T_1>0$. In particular, $\underline{U}_s$ attains a strictly positive minimum and a finite maximum on $[0,R^n]\times[0,T_1]$. Define
	\begin{equation*}
		\Theta_{\max} := \max\left\{M,\, \max_{(s,t)\in[0,R^n]\times[0,T_1]} \underline{U}_s(s,t)\right\} \in (0,\infty),
	\end{equation*}
	and $G_{\min} := \min_{(s,t)\in[0,R^n]\times[0,T_1]} G(\underline{U}_s(s,t)) > 0$, both of which are independent of $\mu$ and $U$.

	Under the assumption $0<\alpha_2<1\le\alpha_1$ and $k>1$, we have for all $\Theta\in(0,\Theta_{\max}]$:
	\begin{equation*}
		\frac{f''(n\Theta)}{\Theta^{k-2}}
		= \chi\alpha_1(\alpha_1-1)n^{\alpha_1-2}\Theta^{\alpha_1-k} + \xi\alpha_2(1-\alpha_2)n^{\alpha_2-2}\Theta^{\alpha_2-k}
		\ge \xi\alpha_2(1-\alpha_2)n^{\alpha_2-2}\Theta_{\max}^{\alpha_2-k} > 0,
	\end{equation*}
	where we used $\alpha_1\ge 1$ and $\alpha_2-k<0$. Setting
	\begin{equation*}
		\mu_0 := \frac{n^{3-k} G_{\min}\, \xi\alpha_2(1-\alpha_2)n^{\alpha_2-2}\Theta_{\max}^{\alpha_2-k}}{k(k-1)} > 0,
	\end{equation*}
	and
	\begin{equation*}
		\mu_* := \min\left\{\mu_0,\, \frac{\tilde{\nu} C\omega_n \min\{T^{\tilde{\nu}-1},(T-T_1)^{\tilde{\nu}-1}\}}{2(\gamma-1)(nM)^k|\Omega|}\right\} > 0,
	\end{equation*}
	we note that $\mu_*$ depends on $M$, but is completely independent of $\mu$ and the solution $U$.

	Now fix any $\mu\in(0,\mu_*]$, and suppose for contradiction that $T_{\max}>T$ and
	\begin{equation*}
		\sup_{(s,t)\in[0,R^n]\times[0,T]} U_s(s,t) \le M.
	\end{equation*}
	Set $\overline{U}(s,t):=U(s,t)$. Then $\overline{U}_s, \underline{U}_s \in L^\infty((0,R^n)\times(0,T_1))$, and for any $\theta\in[0,1)$ and $(\sigma,t)\in[0,R^n]\times[0,T_1]$, the intermediate quantity
	\begin{equation*}
		\Theta(\sigma,\theta) := \theta\overline{U}_s(\sigma,t) + (1-\theta)\underline{U}_s(\sigma,t)
	\end{equation*}
	lies in $(0,\Theta_{\max}]$. By our choice of $\mu_0$ and $\mu\in(0,\mu_*]$, we have
	\begin{equation*}
		n^2 G(\underline{U}_s(s,t))f''(n\Theta) - \mu k(k-1)n^{k-1}\Theta^{k-2} \ge 0
	\end{equation*}
	for all $0<\sigma<s<R^n$, $t\in(0,T_1)$, and $\theta\in[0,1)$. Since $\partial_\sigma\Theta(\sigma,\theta) = \theta\overline{U}_{ss}(\sigma,t) + (1-\theta)\underline{U}_{ss}(\sigma,t) \le 0$ by Lemma \ref{L2.1} and \eqref{3.9}, it follows that
	\begin{align*}
		G(\underline{U}_s(s,t))\partial_\sigma\mathcal{L}_{\mathrm{attr}}(\sigma,t) + \partial_\sigma\mathcal{L}_{\mathrm{logi}}(\sigma,t)
		= \int_0^1 \left(n^2 G(\underline{U}_s(s,t))f''(n\Theta) - \mu k(k-1)n^{k-1}\Theta^{k-2}\right)\partial_\sigma\Theta\,d\theta \le 0,
	\end{align*}
	which verifies the nonlocal kernel monotonicity condition \eqref{2.16} of Lemma \ref{L2.4} on $[0,R^n]\times[0,T_1]$.

	Next, we verify the boundary conditions on $[0,T_1]$. At $s=0$, definition \eqref{2.4} and Lemma \ref{L3.2} yield
	\begin{equation*}
		U(0,t) = 0 = \underline{U}(0,t) \quad\text{for all }t\in[0,T_1].
	\end{equation*}
	At $s=R^n$, since $T \le T^* \le \left(\frac{R^n}{y_1}\right)^{\frac{1}{q}}$, we have $y(R^n,t)=R^n\tau^{-q}\ge R^n T^{-q}\ge y_1$ for all $t\in[0,T_1]$. Since $\tau=T-t\in[T-T_1,T]$, it follows from \eqref{3.13} that
	\begin{equation*}
		\partial_t\underline{U}(R^n,t) \le -\frac{\tilde{\nu} C}{2(\gamma-1)}\tau^{\tilde{\nu}-1} \le -\frac{\tilde{\nu} C}{2(\gamma-1)}\min\left\{T^{\tilde{\nu}-1},(T-T_1)^{\tilde{\nu}-1}\right\},
	\end{equation*}
	which implies
	\begin{equation*}
		\underline{U}(R^n,t) \le \underline{U}(R^n,0) - \frac{\tilde{\nu} C}{2(\gamma-1)}\min\left\{T^{\tilde{\nu}-1},(T-T_1)^{\tilde{\nu}-1}\right\}t \quad\text{for all }t\in[0,T_1].
	\end{equation*}
	On the other hand, by Lemma \ref{L2.2} and $u(r,t)=nU_s(r^n,t)\le nM$ on $[0,R^n]\times[0,T_1]$, we have
	\begin{equation*}
		U_t(R^n,t) = \frac{M'(t)}{\omega_n} = \frac{1}{\omega_n}\int_{\Omega}\left(\lambda u - \mu u^k\right)dx \ge -\frac{\mu}{\omega_n}(nM)^k|\Omega|.
	\end{equation*}
	Integrating over $[0,t]$ and using \eqref{3.16} at $s=R^n$ together with $\mu\in(0,\mu_*]$, we obtain
	\begin{align*}
		U(R^n,t) &\ge U_0(R^n) - \frac{\mu}{\omega_n}(nM)^k|\Omega|t\\
		&\ge \underline{U}(R^n,0) - \frac{\tilde{\nu} C}{2(\gamma-1)}\min\left\{T^{\tilde{\nu}-1},(T-T_1)^{\tilde{\nu}-1}\right\}t \ge \underline{U}(R^n,t)
	\end{align*}
	for all $t\in[0,T_1]$. Combining these boundary relations with the initial condition \eqref{3.16}, we apply the comparison principle stated in Lemma \ref{L2.4} on $[0,R^n]\times[0,T_1]$ to obtain
	\begin{equation*}
		U(s,t) \ge \underline{U}(s,t) \quad\text{for all }(s,t)\in[0,R^n]\times[0,T_1].
	\end{equation*}
	Since $U(0,T_1)=\underline{U}(0,T_1)=0$, the non-negative function $U(\cdot,T_1)-\underline{U}(\cdot,T_1)$ vanishes at $s=0$, so its right-hand derivative at $s=0$ is non-negative, giving
	\begin{equation*}
		M \ge U_s(0,T_1) \ge \underline{U}_s(0,T_1) = C(T-T_1)^{-\delta} > M,
	\end{equation*}
	a contradiction. Hence, either $T_{\max}\le T$ or $\sup_{(s,t)\in[0,R^n]\times[0,T]} U_s(s,t) > M$.
\end{proof}
	
	Equipped with the local well-posedness theory, the nonlocal comparison principle, and the gradient blow-up property driven by the dynamically shrinking subsolution established in the preceding sections, we are now fully prepared to complete the proofs of our main theorems.
	
	\section{Proof of main results}
	
	We are now in a position to prove Theorem \ref{Th1.1} and Theorem \ref{Th1.2}.
	
	\begin{proof}[\textbf{Proof of Theorem \ref{Th1.1}}]
		For any sufficiently small $\varepsilon\in(0,R)$, we consider the regularized non-degenerate problem \eqref{2.6} corresponding to system \eqref{2.3} on $(\varepsilon,R)$. Since $r\ge\varepsilon>0$ and $r^{n-1+\beta}\ge\varepsilon^{n-1+\beta}>0$ on $[\varepsilon,R]$, the system is uniformly parabolic. By Amann's local well-posedness theory for quasilinear parabolic systems \cite[Theorem 7.3 and Corollary 9.3]{Amann1990}, problem \eqref{2.6} admits a unique nonnegative radially symmetric classical solution $(u_\varepsilon,z_\varepsilon)$ up to a maximal existence time $T_{\varepsilon,\max}>0$, satisfying
		\begin{equation*}
			u_\varepsilon\in C^0(\overline{\Omega}_\varepsilon\times[0,T_{\varepsilon,\max}))\cap C^{2,1}(\overline{\Omega}_\varepsilon\times(0,T_{\varepsilon,\max})),\qquad z_\varepsilon\in C^{2,0}(\overline{\Omega}_\varepsilon\times(0,T_{\varepsilon,\max})).
		\end{equation*}
		As established in the proof of Lemma \ref{L2.2}, there exists $T_0>0$ independent of $\varepsilon$ such that $T_{\varepsilon,\max}\ge T_0$, and passing to the limit along a subsequence $\varepsilon_j\searrow 0$ yields a limit pair $(u,z)$ that solves system \eqref{2.3} pointwise with $u\ge 0$ and satisfies the regularity
		\begin{equation*}
			u\in C^0((0,R]\times[0,T_0))\cap C^{2,1}((0,R]\times(0,T_0)),\qquad z\in C^{2,0}((0,R]\times(0,T_0)),
		\end{equation*}
		together with the exact mass evolution identity on $(0,T_{\max})$. The maximal existence time for the classical solution in the punctured domain is defined as
		\begin{equation*}
			T_{\max} := \sup\left\{T>0 \;\middle|\; \exists(u,z)\text{ solves }\eqref{2.3}\text{ in }(0,R]\times(0,T)\right\}.
		\end{equation*}
		Suppose $T_{\max}<\infty$ and $\limsup_{t\nearrow T_{\max}}\|u(\cdot,t)\|_{L^\infty(\Omega)}<\infty$. Since $u_r\le 0$, no blow-up occurs at the origin; thus, for any $K\subseteq(0,R]$, interior Schauder estimates yield $\|u\|_{C^{\vartheta,\vartheta/2}(K)}\le C_K$. According to Amann's theory \cite[Theorem 7.3]{Amann1990}, the solution can be extended to $T_{\max}+\delta_0$, which contradicts the definition of $T_{\max}$ as the maximal existence time. Therefore, the extensibility criterion holds:
		\begin{equation*}
			\limsup_{t\nearrow T_{\max}}\|u(\cdot,t)\|_{L^\infty(\Omega)} = \infty.
		\end{equation*}
		Recall that
		\begin{equation*}
			U(s,t) = \int_0^{s^{\frac{1}{n}}} \rho^{n-1}u(\rho,t)\,d\rho,\qquad U_s(s,t) = \frac{1}{n}u(s^{\frac{1}{n}},t).
		\end{equation*}
		Assume there exist two sets of classical solutions $(u_1,z_1)$ and $(u_2,z_2)$ in the punctured domain. Their corresponding accumulation functions $U_1(s,t)$ and $U_2(s,t)$ satisfy the same scalar nonlocal parabolic equation \eqref{2.5} for $s>0$ with the same initial value $U_1(s,0)=U_2(s,0)=U_0(s)$. Invoking the nonlocal parabolic comparison principle from Lemma \ref{L2.4}, it immediately follows that $U_1(s,t)\equiv U_2(s,t)$ for all $s\in[0,R^n]$ and $t\in[0,T_{\max})$. Differentiating this yields $u_1\equiv u_2$ on $(0,R]$. Utilizing the given zero-integral constraint $\int_0^R r^{n-1}z\,dr=0$, we get $z_1\equiv z_2$, and by the uniqueness of the ordinary differential boundary value problem, it is further deduced that $v_1\equiv v_2$ and $w_1\equiv w_2$. This immediately implies that Theorem \ref{Th1.1} holds.
	\end{proof}
	
	\begin{proof}[\textbf{Proof of Theorem \ref{Th1.2}}]
		By Theorem \ref{Th1.1}, for any given sufficiently regular $u_0$, the system \eqref{2.2} admits a unique classical solution with a maximal existence time $T_{\max}\in(0,\infty]$. Under these conditions, Lemma \ref{L3.2} yields a dynamically shrinking, strictly positive self-similar subsolution $\underline{U}\in C^\infty([0,R^n]\times[0,T))$. By \eqref{2.4} and $s=r^n$, we obtain
		\begin{equation*}
			\int_{B_r(0)} u_0\,dx = \omega_n\int_0^{s^{\frac{1}{n}}} \rho^{n-1}u_0(\rho)\,d\rho = \omega_n U_0(s) = \omega_n U_0(r^n) \quad\text{for all }r\in[0,R].
		\end{equation*}
		Condition \eqref{1.7} implies that
			\begin{align}\label{4.1}
				\int_{B_r(0)} u_0 \,dx  &\ge \omega_n\frac{r^n}{n}\cdot\frac{CT^{\tilde{\nu}} n}{r^n(\gamma-1)}\left(1-\left(\frac{T^q}{T^q+r^n}\right)^{\gamma-1}\right) \notag\\
				&= \frac{CT^{\tilde{\nu}}\omega_n}{\gamma-1}\left(1-\left(\frac{T^q}{T^q+r^n}\right)^{\gamma-1}\right) \quad\text{for }r\in[0,R].
			\end{align}
Combining \eqref{3.7} and $s=r^n$, $y=s\tau^{-q}=s(T-t)^{-q}$, evaluating at $t=0$ yields $\tau=T$, hence $y=sT^{-q}$. Then
			\begin{align}\label{4.2}
				\int_{B_r(0)} u_0\,dx  &\ge \frac{CT^{\tilde{\nu}}\omega_n}{\gamma-1}\left(1-\left(\frac{T^q}{T^q+\frac{y}{T^{-q}}}\right)^{\gamma-1}\right)\notag\\
				&= \frac{CT^{\tilde{\nu}}\omega_n}{\gamma-1}\left(1-\frac{1}{(1+y)^{\gamma-1}}\right)  \notag\\
				&= \omega_n\underline{U}(s,0) \quad\text{for }s\in[0,R^n].
			\end{align}
		It follows immediately from \eqref{4.1} and \eqref{4.2} that
		\begin{equation*}
			U_0(s) \ge \underline{U}(s,0) \quad\text{for all }s\in[0,R^n].
		\end{equation*}
		Applying Lemma \ref{L3.3}, we deduce $T_{\max}\le T<\infty$. By the extensibility criterion stated in Theorem \ref{Th1.1}, finiteness of $T_{\max}$ implies finite-time blow-up of $u$, i.e.
		\begin{equation*}
			\limsup_{t\nearrow T_{\max}}\|u(\cdot,t)\|_{L^\infty(\Omega)} = \infty.
		\end{equation*}
		This completes the proof of Theorem \ref{Th1.2}.
	\end{proof}
	
	\section*{Acknowledgements}
	This work was supported by the National Natural Science Foundation of China (No. 12261053) and the Special Basic Cooperative Research Programs of Yunnan Provincial Undergraduate Universities Association (No. 202301BA070001-002).
	
	\section*{Declaration of competing interest}
	The authors have no conflicts of interest to declare.
	
	\section*{Data availability}
	No data was used for the research described in the article.

\end{document}